\documentclass[12pt,reqno]{amsart}

\usepackage[shortlabels]{enumitem}
\usepackage{amsmath,amssymb,amsthm,mathtools}
\usepackage{xcolor}
\usepackage[colorlinks,linkcolor={blue},citecolor={blue},urlcolor={red}]{hyperref}
\usepackage[nobysame]{amsrefs}
\hypersetup{pdftitle={Mass decomposition at finite-time blow-up for the focusing mass-critical nonlinear Schrodinger equation},pdfauthor={Lei Zhang},pdfsubject={Mass concentration and finite-time blow-up}}
\usepackage{orcidlink}
\DeclareRobustCommand{\orcidid}{\texorpdfstring{\textsuperscript{\orcidlink{0000-0003-1514-3795}}}{}}

\newtheorem{theorem}{Theorem}[section]
\newtheorem{lemma}[theorem]{Lemma}
\newtheorem{proposition}[theorem]{Proposition}
\theoremstyle{definition}
\newtheorem{definition}[theorem]{Definition}
\newtheorem{remark}[theorem]{Remark}
\numberwithin{equation}{section}
\newcommand{\R}{\mathbb R}
\newcommand{\Mass}{\mathcal{M}}
\newcommand{\Energy}{\mathcal{E}}
\newcommand{\norm}[1]{\left\|#1\right\|}

\newcommand{\one}{\mathbf 1}
\newcommand{\Id}{\mathrm{Id}}
\newcommand{\dist}{\operatorname{dist}}
\newcommand{\supp}{\operatorname{supp}}
\newcommand{\tr}{\operatorname{tr}}
\newcommand{\Rea}{\operatorname{Re}}
\newcommand{\Ima}{\operatorname{Im}}
\newcommand{\X}{\mathcal X}
\newcommand{\U}{\mathcal U}
\allowdisplaybreaks[2]
\title[Mass decomposition at finite-time blow-up]{Mass decomposition at finite-time blow-up for the focusing mass-critical nonlinear Schr\"odinger equation}
\author[Lei Zhang]{Lei Zhang\orcidid}
\address{School of Mathematics and Statistics, Hubei Key Laboratory of Engineering Modeling and Scientific Computing, Huazhong University of Science and Technology}
\email{lei\_zhang@hust.edu.cn}
\date{}
\begin{document}
\begin{abstract}
We resolve the mass-decomposition conjecture for the focusing mass-critical nonlinear Schrödinger equation in arbitrary dimensions, which was proposed  by Merle and Rapha\"el \cite{mr} and then stated explicitly  in Rapha\"el's Clay lecture notes \cite{raphael}*{p.~280}. More precisely, we show that, for every finite-time $H^1(\R^d)$ blow-up solution in any dimension $d\ge1$,  the mass measure converges along the full time variable to $|u^*|^2\,dx+\sum_{j=1}^Jm_j\delta_{a_j}$, where $u^*\in L^2(\R^d)$ is uniquely determined and each atom has mass $m_j\ge \Mass_Q$. We also prove strong $L^2$ convergence to $u^*$ outside every fixed neighborhood of the concentration set and derive the improved upper bound $J\le \frac{\Mass(u_0)-\|u^*\|_2^2}{\Mass_Q}$. The proof combines a time-integrated pressure estimate for a degenerate localized virial identity, an extremal selection of the concentration points, and a two-sided frequency decomposition adapted to the terminal time.
\end{abstract}
\maketitle

\section{Introduction}\label{sec:intro}

We consider the  Cauchy problem for the focusing nonlinear Schr\"odinger equation on $\R^d$ with $d\ge1$:
\begin{equation}\label{eq:nls}
\begin{cases}
 i\partial_t u+\Delta u+|u|^{\frac{4}{d}}u=0,\\
 u(0)=u_0 \in H^1(\R^d).
\end{cases}
\end{equation}
The equation \eqref{eq:nls} is invariant under the rescaling
$
 u(t,x)\mapsto \lambda^{\frac{d}{2}}u(\lambda^2t,\lambda x)$ for  $\lambda>0$, 
which preserves the $L^2(\R^d)$ norm, and hence \eqref{eq:nls} is mass critical.  

Set
\[
 p=\frac4d,\quad q=2+p=\frac{2(d+2)}d, \quad F(z)=|z|^pz.
\]
 For any $f\in H^1(\R^d)$,  the associated mass and energy are defined by
\[
 \Mass(f)=\int_{\R^d}|f|^2\,dx,
 \quad
 \Energy(f)=\frac12\int_{\R^d}|\nabla f|^2\,dx-\frac1q\int_{\R^d}|f|^q\,dx.
\]
We denote their conserved values along the $H^1$ flow by $\Mass=\Mass(u_0)$ and $\Energy=\Energy(u_0)$.

Let $Q\in H^1(\R^d)$ be the positive radial ground state solving
$
 -\Delta Q+Q=Q^{1+p},
$
and set $\Mass_Q=\|Q\|_2^2$.  By  using Weinstein's sharp Gagliardo--Nirenberg inequality \cite{weinstein}  and the conservation of mass and energy, we obtain
\[
 \Energy\ge\frac12\left[1-\left(\frac{\Mass}{\Mass_Q}\right)^{\frac{2}{d}}\right]\|\nabla u(t)\|_2^2.
\]
It then follows that  the positive coefficient gives a uniform gradient bound in the case of  $\Mass<\Mass_Q$, which together with the mass conservation  gives a uniform $H^1$ bound for solutions to \eqref{eq:nls}, so the local theory extends the solution globally. In the same mass range, Dodson \cite{dodson} proved global well-posedness and scattering for $L^2$ initial data. At mass $\Mass_Q$, the pseudoconformal transform of the standing wave $e^{it}Q$ yields \cite{klvz}
\[
 v_T(t,x)=\frac{1}{(T-t)^{\frac{d}{2}}}Q\!\left(\frac{x}{T-t}\right)
 \exp\!\left(\frac{i}{T-t}-\frac{i|x|^2}{4(T-t)}\right),
 \quad t<T.
\]
A change of variables gives $\Mass(v_T(t))=\Mass_Q$. Since $Q$ is real, differentiating the phase contributes a nonnegative term to the squared gradient norm, and thus $\|\nabla v_T(t)\|_2\ge(T-t)^{-1}\|\nabla Q\|_2$. As a result,  $v_T$ blows up at $T$, and $\Mass_Q$ is the least mass at which finite-time $H^1$ blow-up can occur.

The pseudoconformal solution $v_T$ also shows how the conserved mass can concentrate at blow-up. A change of variables gives $|v_T(t,x)|^2\,dx\rightharpoonup\Mass_Q\delta_0$ as $t\uparrow T$. The $L^2$-concentration result of Merle and Tsutsumi \cite{merletsutsumi} for radial data in $d\ge2$ was extended to general data by Nawa \cite{nawa99}. In the formulation of Rapha\"el \cite{raphael}*{Theorem~2.4, p.~279}, if an $H^1$ solution $u$ of \eqref{eq:nls} blows up at a finite time $T$, there is a time-dependent center $x(t)$ such that
\[
 \liminf_{t\uparrow T}\int_{B(x(t),R)}|u(t,x)|^2\,dx\ge\Mass_Q
 \quad\text{for every fixed }R>0.
\]
This leaves open whether concentration occurs at fixed spatial points, how much mass accumulates at each, and whether the solution has a terminal profile away from them.

\begin{quote}
\textbf{The mass-decomposition conjecture.} As formulated in Rapha\"el's lecture notes \cite{raphael}*{p.~280}, the conjecture of Merle and Rapha\"el \cite{mr} predicts that if an $H^1$ solution $u$ blows up at a finite time $T$, then its mass measures $|u(t,x)|^2\,dx$ converge as $t\uparrow T$ to the sum of a regular part $|u^*(x)|^2\,dx$, with $u^*\in L^2(\R^d)$, and $J$ atoms at fixed spatial points, with $J\le \frac{\Mass(u_0)}{\Mass_Q}$. Each atom carries at least the ground-state mass $\Mass_Q$, and $u(t)$ converges strongly in $L^2$ to $u^*$ outside every fixed neighborhood of the concentration set.
\end{quote}

The main contribution of this paper is to establish the terminal mass decomposition for arbitrary finite-time $H^1$ blow-up solutions in every dimension $d\ge1$. This resolves the above conjecture  without radial symmetry, finite variance, an upper bound on the initial mass, or a prescribed blow-up rate. The main issues are to select one finite set of fixed concentration points uniformly over all terminal sequences, obtain critical spacetime control away from that set, and identify a unique $L^2$ terminal remainder to which the solution converges strongly outside the concentration points. 

\subsection{Related work}

The early results on mass concentration give ground-state mass lower bounds on shrinking spatial scales and, for particular classes of initial data, provide more detailed information on the concentration centers and limiting profiles \cites{merletsutsumi,nawa92,nawa94,nawa99}. Bourgain \cite{bourgain} proved the two-dimensional mass-concentration theorem using refined Strichartz estimates and Fourier restriction methods. Merle and Vega \cite{merlevega} established a compactness result at blow-up time for $L^2$ solutions in two dimensions, while B\'egout and Vargas \cite{begoutvargas} extended the Bourgain-type concentration argument to arbitrary dimensions. Related compactness and profile-decomposition methods were developed by Keraani and by Hmidi and Keraani \cites{keraani,hmidiKeraani}. Collectively, these results give strong information at shrinking scales, either by locating regions that carry a definite amount of mass or by obtaining compactness after rescaling and passage to a subsequence. They do not, for general $H^1$ data, identify a unique terminal measure along the full time variable or show that its singular part consists of finitely many atoms at fixed spatial points, with strong $L^2$ convergence of the remainder away from those points.

More precise descriptions are available in special dynamical regimes. Merle \cite{merle} constructed solutions with exactly $k$ prescribed blow-up points, each carrying the ground-state mass. Nawa \cites{nawa94,nawa99} obtained asymptotic and limiting profiles for selected classes of initial data, including descriptions in terms of finite superpositions of global, zero-energy, $H^1$-bounded solutions. Near the ground-state mass, Merle and Rapha\"el developed a detailed theory of the blow-up profile, the log--log regime, and mass quantization \cites{mr04,mr05,mr}. These results provide a much more precise separation of the singular component and the regular remainder, but rely on near-threshold or otherwise structured dynamics. They therefore do not establish the conjectured decomposition for arbitrary finite-time $H^1$ blow-up solutions.

Gao \cite{gao} returned directly to the conjecture, studying radial solutions and concentration at several points with different speeds. His results establish the conjecture in certain cases but do not cover arbitrary nonradial $H^1$ data. The distinction from the preceding concentration theorems is important: the conjecture requires fixed spatial concentration centers, convergence without passage to a subsequence, and a single $L^2$ function representing the regular part, with strong convergence away from the concentration set. The mass condition is only the lower bound $m_j\ge \Mass_Q$ for each atom; it is not an integer-multiple quantization statement.

Threshold and compactness results provide further information, but address a different part of the dynamics. Tao et~al.~\cite{tvz} showed that failure of the mass-critical scattering theory produces a minimal-mass blow-up solution whose orbit is compact modulo the symmetries of the equation. Killip et~al.~\cite{klvz} classified radial minimal-mass nonscattering solutions in dimensions $d\ge4$. In one dimension, Tzirakis \cite{tzirakis} proved mass-concentration results for the quintic equation at the $L^2$ level. Fan \cite{fan} established subsequential weak convergence, after scaling and phase modulation, to the ground state for radial non-scattering $L^2$ solutions with mass just above the threshold, together with partial results for minimal-mass blow-up. These works clarify threshold dynamics and the emergence of a ground-state profile, but their conclusions are restricted to radial or near-threshold regimes, or are formulated sequentially after rescaling. They do not yield the full terminal measure decomposition for arbitrary $H^1$ blow-up solutions.

A particularly relevant recent advance is the work of Kwak and Kwon \cite{kk}. Their first theorem rules out blow-up at the self-similar rate for arbitrary finite-time $L^2$ blow-up solutions in every dimension. For radial solutions in dimensions $d\ge2$, their second theorem constructs a profile $z^*\in L^2$ and proves strong convergence to $z^*$ outside the shrinking ball $B(0,\rho\sqrt{T-t})$, for each fixed $\rho>0$. Combined with their self-similar concentration theorem, these results imply the radial one-center version of the terminal mass decomposition, i.e., the terminal defect is supported at the origin and has mass at least $\Mass_Q$.  The result substantially advances the radial case, but it does not address general nonradial solutions, for which several distinct concentration centers may occur and must be selected simultaneously.

\subsection{Main result}
In the conjecture, the blow-up time is the finite endpoint of the maximal forward $H^1$ evolution for \eqref{eq:nls}.

\begin{definition}\label{def:h1-solution}
Let $u_0\in H^1(\R^d)$ and $0<T\le\infty$. A function $u\in C([0,T);H^1(\R^d))$ is an $H^1$ solution of \eqref{eq:nls} if the Duhamel identity
\[
 u(t)=e^{it\Delta}u_0+i\int_0^t e^{i(t-s)\Delta}F(u(s))\,ds
\]
holds in $H^{-1}(\R^d)$ for every $t\in[0,T)$. The solution is \emph{maximal forward} if it admits no extension as an $H^1$ solution to an interval $[0,T')$ with $T'>T$.
\end{definition}

For a maximal forward solution with $T<\infty$, the $H^1$ continuation criterion and conservation of mass give $\|\nabla u(t)\|_2\to\infty$ as $t\uparrow T$. The following theorem describes the distribution of the conserved mass in this limit.
  
\begin{theorem}\label{thm:main}
Let $d\ge1$, and let $u\in C([0,T);H^1(\R^d))$ be the maximal forward solution of \eqref{eq:nls}, where $0<T<\infty$. There exist $u^*\in L^2(\R^d)$, a nonempty finite set $S=\{a_1,\ldots,a_J\}\subset\R^d$ of distinct points, and masses $m_1,\ldots,m_J$ with the following properties. For $R>0$, set $\Omega_R=\{x\in\R^d:\dist(x,S)>R\}$. All limits below are taken as $t\uparrow T$ without passage to a subsequence.
\begin{enumerate}
\item[\textup{(i)}] \textup{\textsf{Terminal convergence.}} The mass measures satisfy
\begin{equation}\label{eq:mainmeasure}
 |u(t,x)|^2\,dx\rightharpoonup |u^*(x)|^2\,dx+\sum_{j=1}^Jm_j\delta_{a_j},
\end{equation}
where the convergence is narrow, in the sense of testing against every bounded continuous function. Moreover, $u(t)\rightharpoonup u^*$ weakly in $L^2(\R^d)$ and
\[
 \|u(t)-u^*\|_{L^2(\Omega_R)}\longrightarrow0
 \quad\text{for every }R>0.
\]

\item[\textup{(ii)}] \textup{\textsf{Mass balance and uniqueness.}} Every atom has mass $m_j\ge \Mass_Q$, and
\begin{equation}\label{eq:mainmass}
 \Mass(u_0)=\Mass(u^*)+\sum_{j=1}^Jm_j,
 \quad
 1\le J\le\frac{\Mass(u_0)-\Mass(u^*)}{\Mass_Q}.
\end{equation}
The pairs $(a_j,m_j)$ are uniquely determined up to permutation.

\item[\textup{(iii)}] \textup{\textsf{Exterior regularity.}} For every $R>0$ and every $\chi\in C_c^\infty(\R^d\setminus S)$,
\begin{equation}\label{eq:mainregularity}
 \int_0^T\int_{\Omega_R}|u(t,x)|^q\,dx\,dt<\infty,
 \quad
 \chi u\in L^2(0,T;H^{\frac{1}{2}}(\R^d)).
\end{equation}
\end{enumerate}
\end{theorem}

\begin{remark}
By taking account of the mass of the regular part, the bound on $J$ in \eqref{eq:mainmass} refines the  bound $J\le \frac{\Mass(u_0)}{\Mass_Q}$ conjectured  \cite{raphael}*{p.~280}. The lower bound $m_j\ge\Mass_Q$ on the mass of each atom is sharp. Indeed, the pseudoconformal transform of the ground state has mass density
$
 (T-t)^{-d}Q^2\!\left(\frac{x}{T-t}\right),
$
which converges narrowly to $\Mass_Q\delta_0$ by a change of variables and dominated convergence. Thus an atom of exactly the ground-state mass can occur.
\end{remark}

\subsection{Main idea of the proof}   We obtain the terminal mass decomposition by choosing a fixed finite set of candidate concentration points and controlling the flow away from it up to the blow-up time. The exterior estimates determine the terminal measure and allow a comparison with the subthreshold flow near an individual atom. The local mass threshold for these estimates must be fixed before the concentration points and the radii of their neighborhoods are chosen.

The first component is a time-integrated estimate for the nonlinear term in the localized virial identity. For the localized weight $A$, the matrix $B=2\Id-\nabla^2 A$ degenerates near the candidate concentration points. In dimensions $d\ge2$, its radial and tangential eigenvalues vanish at different rates, preventing pointwise absorption by the scalar sharp Gagliardo--Nirenberg inequality with constants uniform in the geometry. The cutoff Strichartz estimate of Lemma~\ref{lem:cutoff} uses a time partition based on the localized critical norm and the cutoff commutator to obtain an arbitrarily small coefficient for the nonlinear term. Summing over a weighted covering of the transition layers gives \eqref{eq:pressure} in Proposition~\ref{prop:pressure},
\[
 P_B(I)\le C_0+C_1\int_I K_B(t)^{\frac{1}{2}}\,dt.
\]
Here $P_B(I)$ integrates the nonlinear term with weight $\tr B$, and $K_B(t)$ is the kinetic energy weighted by $B$. The bound holds in every dimension on compact intervals with small exterior local and far-field mass. The mass threshold depends only on $d$ and the fixed cutoff profiles.

The second component starts from Lemma~\ref{lem:virial}, which converts the pressure estimate into a virial increment bound. Applied at large spatial scales, this bound gives tightness of the mass measures. For each $k$ we maximize the mass carried by at most $k$ points over all subsequential terminal measures. A sufficiently small gap between successive maxima bounds the local mass away from the selected points whenever the mass near them stays close to the maximum. A maximizing subsequence enters this range at arbitrarily late times, and almost-concavity of the truncated variance forces one such interval to reach $T$. Proposition~\ref{prop:fixed} gives the same finite set $S$ for every sufficiently small fixed $r$. For each $r$, the exterior local mass is at most $m$ on some interval $[t_r,T)$ and $\int_{t_r}^T(T-t)K_{B_r}(t)\,dt<\infty$.

The third component combines the small local mass and the weighted kinetic bound in the localized spacetime estimate of Lemma~\ref{lem:block}. On each block of a compact time interval, we split the localized Duhamel formula at a frequency proportional to the inverse distance from the block to the interval's right endpoint. We propagate the low frequencies backward from that endpoint and the high frequencies forward from selected earlier times. Spatial separation controls the low-frequency commutator, and the weighted kinetic integral controls the high-frequency terms. After summation over the time blocks and the spatial covering, the small local mass gives the nested estimate \eqref{eq:nested} in the form
\[
 X(R;I)\le \frac{1}{2}X(r;I)+C_0(R-r)^{-P},
 \quad X(s;I)=\int_I\int_{\Omega_s}|u|^q\,dx\,dt.
\]
The additive constant is uniform in the endpoints of $I$ and the nested radii. Iteration on compact intervals, followed by passage to $T$, gives the exterior critical spacetime bound. Together with local smoothing, this gives a strong exterior $L^2$ trace and convergence of localized mass moments, which determine the terminal measure. The exterior estimates also control the cutoff errors near an atom. The uniform subthreshold scattering bound from Dodson's theorem and the critical-mass reduction of Tao et~al.\ then excludes atoms of mass strictly between $0$ and $\Mass_Q$. In the absence of atoms, mass balance would give strong $L^2$ convergence, and persistence of regularity would allow $H^1$ continuation past $T$.

\subsection{Organization}
Section~\ref{sec:local} establishes the time-integrated pressure estimate and the localized virial bound, then uses spatial tightness and extremal selection to identify a fixed finite concentration set. Section~\ref{sec:terminal} proves exterior critical spacetime integrability by a two-sided frequency decomposition and nested-region absorption. It then combines local smoothing with the subthreshold scattering theory to obtain the unique terminal trace, strong exterior convergence, and the sharp lower bound on each atomic mass.

\section{Localized virial estimates and selection of the concentration set}\label{sec:local}
We write $\U(t)=e^{it\Delta}$ and, for a time interval $I$, set
\[
 \|v\|_{\X(I)}=\|v\|_{L_t^\infty L_x^2(I)}+\|v\|_{L^q(I\times\R^d)}.
\]
The diagonal pair $(q,q)$ is Schr\"odinger admissible in every dimension $d\ge1$, since $\frac{2}{q}+\frac{d}{q}=\frac{d}{2}$; in particular, $q>2>q'$. We use the standard inhomogeneous estimate
\begin{equation}\label{eq:strichartz}
 \left\|\U(t-a)f+\int_a^t\U(t-s)(G+H)(s)\,ds\right\|_{\X(I)}
 \le C_d\left(\|f\|_2+\|G\|_{L^{q'}(I\times\R^d)}+\|H\|_{L_t^1L_x^2(I)}\right),
\end{equation}
together with its backward form. These estimates follow from the usual Strichartz inequalities \cite{kt}, and the $L_t^1L_x^2$ term follows from Minkowski's inequality. We also use the local $L^2$ theory in $C_tL_x^2\cap L^q_{t,x}$ and the $H^1$ local theory with conservation of mass and energy \cites{cw,tvz}. Unless stated otherwise, constants denoted by $C_d$ may depend on the dimension and the fixed cutoff profiles. Any additional dependence on geometric parameters will be indicated explicitly. The notation $\lesssim$ follows the same convention.

\subsection{Regularity persistence and local Strichartz control}
We first record the persistence estimate used on compact subintervals of the lifespan and in the final continuation argument.

\begin{lemma}\label{lem:persistence}
Let $v$ be an $L^2$ solution of \eqref{eq:nls} on a finite closed interval $I=[a,b]$ with $v\in C(I;L^2)\cap L^q(I\times\R^d)$ and $v(a)\in H^1$. Then $v\in C(I;H^1)$ and $\nabla v\in\X(I)$.
\end{lemma}
\begin{proof}
For $y\in\R^d\setminus\{0\}$ put $D_yv=\frac{v(\cdot+y)-v}{|y|}$. The pointwise inequality
\begin{equation}\label{eq:nonlineardifference}
 |F(z)-F(w)|\le C_p(|z|^p+|w|^p)|z-w|
\end{equation}
holds for all $p>0$ by the real derivative of $F:\mathbb C\to\mathbb C$. By translation invariance, H\"older's inequality and \eqref{eq:strichartz}, for a subinterval $J=[c,e]\subset I$,
\[
 \norm{D_yv}_{\X(J)}\le C_d\norm{D_yv(c)}_2
  +C_d\norm{v}_{L^q(J\times\R^d)}^p\norm{D_yv}_{L^q(J\times\R^d)}.
\]
For each fixed $y\ne0$, the left-hand side is finite before absorption because $D_yv$ is a difference of translates of an $L^2\cap L^q$ function. Partition $I$ into finitely many consecutive intervals on which the critical norm of $v$ is small enough to absorb the last term. On the first interval, the initial difference quotient is bounded by $\norm{\nabla v(a)}_2$, uniformly in $y$. The resulting $L_t^\infty L_x^2$ bound holds at every time, including the right endpoint, by continuity of $D_yv$ in $L^2$. The difference-quotient characterization of $H^1$, applied along each coordinate, gives $v(e)\in H^1$ and a uniform $H^1$ bound on the interval. Weak compactness of the coordinate difference quotients in $L^q_{t,x}$ gives the corresponding $L^q$ bound for $\nabla v$. Iteration over the partition yields $\nabla v\in\X(I)$. The Sobolev chain rule gives
\[
 |\nabla F(v)|\le C_p|v|^p|\nabla v|
\]
almost everywhere. Hence $\nabla F(v)\in L^{q'}(I\times\R^d)$, since $(p+1)q'=q$. Differentiating the Duhamel formula in distributions and applying the dual Strichartz estimate gives $\nabla v\in C(I;L^2)$. This proves the claim, including when $p<1$.
\end{proof}
 
We first derive a spacetime estimate that yields the small coefficient needed for the virial argument. This estimate is integrated over time and does not provide a pointwise bound valid at every instant.

\begin{lemma}\label{lem:cutoff}
Let $I=[a,b]\subset[0,T)$ with $b<T$, and let $0\le\zeta\le1$ be a smooth spatial cutoff with bounded first and second derivatives. We allow $\zeta$ to equal one outside a compact set. Write $P=\supp\zeta$, let $D\subset\{\zeta=1\}$ be measurable, and set
\[
 X_P(I)=\int_I\int_P |u|^q\,dx\,dt,\quad
 L_\zeta(I)=\int_I\norm{[\Delta,\zeta]u(t)}_2\,dt.
\]
For every $\theta>0$, there are $m_0=m_0(d,\theta)>0$ and $C=C(d,\theta)$ with the following property. If $\sup_{t\in I}\norm{\zeta u(t)}_2^2\le m\le m_0$, then
\begin{equation*}
 \int_I\int_D |u|^q\,dx\,dt\le C m^{\frac{q}{2}}+\theta X_P(I)+C L_\zeta(I).
\end{equation*}
In particular, $m_0$ and the coefficient of $X_P(I)$ do not depend on the support or derivatives of $\zeta$, the number of cutoffs in a subsequent covering, or the length of $I$.
\end{lemma}

\begin{proof}
Since $I\Subset[0,T)$, both $X_P(I)$ and $L_\zeta(I)$ are finite. Fix $0<\sigma\le1$ and partition $I$ according to the increasing cumulative function
\[
 t\longmapsto \sigma^{-q}X_P([a,t])+\sigma^{-1}L_\zeta([a,t]).
\]
Subdivide $I$ successively whenever the increment reaches one, leaving at most one final interval with a smaller increment. On each resulting interval $J$ we have $X_P(J)\le\sigma^q$ and $L_\zeta(J)\le\sigma$. Continuity of the cumulative function gives the following upper bound on the number of intervals:
\[
 1+\sigma^{-q}X_P(I)+\sigma^{-1}L_\zeta(I).
\]
The localized function $\zeta u$ satisfies
\[
 (i\partial_t+\Delta)(\zeta u)=-\zeta F(u)+[\Delta,\zeta]u.
\]
Using \eqref{eq:strichartz} from the left endpoint of each $J$ and $(1+p)q'=q$, we obtain
\[
 \norm{\zeta u}_{L^q(J\times\R^d)}
 \le C_d\bigl(\sqrt m+X_P(J)^{\frac{1}{q'}}+L_\zeta(J)\bigr).
\]
Raising this estimate to the power $q$ and summing over the subintervals gives the stated bound. Indeed, since $\frac{q}{q'}=1+p$, each interval contributes at most $\sigma^{pq}X_P(J)$ from the nonlinear term and $\sigma^{q-1}L_\zeta(J)$ from the commutator term, apart from the fixed factor $C_d$. It follows that
\begin{align*}
 \int_I\int_D |u|^q\,dx\,dt
 &\le C_dm^{\frac{q}{2}}
  +C_d\bigl(m^{\frac{q}{2}}\sigma^{-q}+\sigma^{pq}\bigr)X_P(I)\\
 &\quad+C_d\bigl(m^{\frac{q}{2}}\sigma^{-1}+\sigma^{q-1}\bigr)L_\zeta(I).
\end{align*}
With a common enlarged constant $C_d\ge1$, one can take
\[
 \sigma=\min\{1,\left(\frac{\theta}{2C_d}\right)^{\frac{1}{pq}}\},\quad
 m_0=\min\{1,\sigma^2\left(\frac{\theta}{2C_d}\right)^{\frac{2}{q}}\}.
\]
The coefficient of $X_P(I)$ is then at most $\theta$, and that of $L_\zeta(I)$ is bounded in terms of $d,\theta$. This proves the claim.
\end{proof}

\subsection{Degenerate transition layers and a uniform covering}
Fix $r>0$ and a finite set $S=\{a_1,\ldots,a_J\}$ whose points are separated by more than $4r$. Set
\begin{equation*}
 \Omega_r=\{x:\dist(x,S)>r\},\quad \ell=\frac{r}{100}.
\end{equation*}
Choose $R>0$ with all $B(a_j,2r)\subset B(0,\frac{R}{2})$. We assume, on an interval $I_0\subset[0,T)$, that
\begin{equation}\label{eq:smallmass}
 \sup_{t\in I_0}\sup_{y\in\R^d}\int_{B(y,\ell)\cap\Omega_r}|u(t,x)|^2\,dx\le m,
 \quad
 \sup_{t\in I_0}\int_{|x|>R}|u(t,x)|^2\,dx\le m.
\end{equation}
The smallness threshold $m$ will be chosen independently of $S$, $r$, and $R$.

Fix a nondecreasing $g\in C^8(\R)$ satisfying
\[
 g(s)=0\ (\mathrm{for}~s\le0),\quad g(s)=s^9\ (\mathrm{for}~0\le s\le\frac{1}{8}),\quad g(s)=1\ (\mathrm{for}~s\ge1),\quad 0\le g\le1.
\]
Such a profile is obtained by a fixed smooth, nondecreasing extension of $s^9$ from $[0,\frac{1}{8}]$ to the constant value one on $[1,\infty)$. Define
\begin{equation}\label{eq:variance}
 A_j(x)=-\int_{|x-a_j|}^{2r}2s\left[1-g\!\left(\frac{s-r}{r}\right)\right]ds\quad (|x-a_j|<2r),
 \quad A_j=0\quad (|x-a_j|\ge2r),
\end{equation}
and set $A=\sum_j A_j$, $B=2\Id-\nabla^2 A$. On $B(a_j,r)$, each $A_j$ agrees with $|x-a_j|^2$ up to an additive constant. Its regularity at $a_j$ is therefore immediate. In the transition region $r<\rho=|x-a_j|<2r$, let $s=\frac{\rho-r}{r}$ and $e=\frac{x-a_j}{\rho}$. The radial Hessian formula gives, in every dimension $d\ge1$,
\begin{equation}\label{eq:eigenvalues}
 B=2g(s)\Id+2(1+s)g'(s)e\otimes e.
\end{equation}
Thus $B\ge 2g(s)\Id$ in each transition layer, $B=0$ on the inner balls, and $B=2\Id$ outside the outer balls. Taking the trace in the region $0<s\le\frac{1}{8}$ yields
\[
 \tr B=2d s^9+18(1+s)s^8.
\]
Consequently,
\begin{equation}\label{eq:vanishing}
 c_d s^8\le\tr B\le C_d s^8,\quad B\ge 2s^9\Id.
\end{equation}
When $d\ge2$, the tangential eigenvalue is $2s^9$ and the radial eigenvalue is $2s^9+18(1+s)s^8$. When $d=1$, $e\otimes e=\Id$ and $B=(18+20s)s^8$ is a scalar. In particular, \eqref{eq:vanishing} holds in both cases. Also $\norm{\Delta^2A}_\infty\le C_dr^{-2}$, because the supports of the individual wells are disjoint.

For $t<T$ and each compact time interval $I$, define
\[
 K_B(t)=\int_{\R^d}(B\nabla u)\cdot\nabla\overline u\,dx,
 \quad P_B(I)=\int_I\int_{\R^d}\tr B\,|u|^q\,dx\,dt.
\]
Since $B$ is symmetric and nonnegative, $K_B(t)$ is real and nonnegative.

\begin{proposition}\label{prop:pressure}
There exists $m_{\mathrm p}>0$, depending only on $d$ and the fixed cutoff profiles, such that \eqref{eq:smallmass} with $m\le m_{\mathrm p}$ implies
\begin{equation}\label{eq:pressure}
 P_B(I)\le C_0+C_1\int_I K_B(t)^{\frac{1}{2}}\,dt
 \quad(I=[a,b]\subset I_0,\ b<T).
\end{equation}
The constants $C_0$ and $C_1$ may depend on $d,\Mass,T,r,R,J$ and the fixed profiles, but are independent of the endpoints of $I$. In the unit-scale single-well case, if the entire exterior mass is bounded by $m$ and $|I|\le1$, the constants can be chosen to depend only on $d,\Mass$ and the fixed profiles.
\end{proposition}

\begin{proof} \textit{Step 1: construction of a geometry-uniform covering.}
We construct a countable family of cutoffs $\zeta_\nu$, measurable sets $D_\nu\subset\{\zeta_\nu=1\}$, supports $P_\nu=\supp\zeta_\nu$, and positive weights $\omega_\nu$ such that
\begin{equation}\label{eq:cover}
 \tr B\le C_*\sum_\nu\omega_\nu\one_{D_\nu},\quad
 \sum_\nu\omega_\nu\one_{P_\nu}\le C_*\tr B,\quad
 \sum_\nu\omega_\nu<\infty.
\end{equation}
The key point is that $C_*$ depends only on the dimension and the fixed cutoff profiles, and is therefore independent of the geometric parameters and the number of cores. Thus the pressure threshold is positive for each fixed $d$ and is uniform in the geometric parameters; no lower bound uniform as $d\to\infty$ is claimed.

Fix $n_0=12$ and $\delta_n=2^{-n}$ for $n\ge n_0$. For each $j$, cover the shells
\[
 D_{j,n}=\{x:\frac{\delta_n}{2}<\frac{|x-a_j|-r}{r}\le\delta_n\}
\]
by angular caps of fixed small angular radius. When $d=1$, use the two directions of $\mathbb S^0=\{-1,1\}$, with their characteristic functions as angular cutoffs; the resulting spatial cutoffs are smooth because their radial factors vanish near the center. When $d\ge2$, take a maximal $10^{-4}$-separated set on the unit sphere in the chordal metric, and smooth angular cutoffs supported in the caps of chordal radius $2\cdot10^{-4}$, equal to one on the caps of radius $10^{-4}$. The number of caps and the overlap bound depend only on $d$. Multiply each angular cutoff by a radial cutoff equal to one on $[\frac{\delta_n}{2},\delta_n]$ and supported in $(\frac{\delta_n}{4},2\delta_n)$ in the variable $s$. Define $D_\nu$ by the smaller angular cap and the shell, and $P_\nu$ by the enlarged supports. Put $\omega_\nu=\delta_n^8$. Each support is contained in $\Omega_r$ and in a ball of radius $\ell$: its distance from $a_j+r\omega$ for the cap center $\omega$ is less than $r(2\delta_{n_0}+3\cdot10^{-4})<\ell$. These supports remain in $B(a_j,2r)$, so those belonging to different cores do not intersect. On each such support,
\begin{equation}\label{eq:collar}
 \tr B\asymp_d\delta_n^8,\quad \lambda_{\min}(B)\ge c_d\delta_n^9,
 \quad
 |\nabla\zeta_\nu|\le C_d(\delta_n r)^{-1},\quad
 |\Delta\zeta_\nu|\le C_d(\delta_n r)^{-2}.
\end{equation}
At any point in a transition region, only a bounded number of indices $n$ can occur, because $\frac{\delta_n}{4}<s<2\delta_n$. The angular overlap is also bounded independently of $j$, $n$, and $r$. The bounds in \eqref{eq:collar} use only \eqref{eq:vanishing} and the cutoff derivative bounds, and apply in dimension one as well.

To cover the remainder of the bounded exterior, set
\[
 E_{\rm rem}=\{x: |x|\le2R,\ |x-a_j|\ge r(1+\delta_{n_0})\text{ for all }j\}
\]
and use the lattice $\Lambda=h\mathbb Z^d$ with $h=\frac{\delta_{n_0}r}{128\sqrt d}$. Retain those $y\in\Lambda$ for which $\dist(y,E_{\rm rem})\le\sqrt d\,h$. For each retained point choose a rescaled smooth cutoff $\zeta_y$ equal to one on
\[
 D_y=B(y,\sqrt d\,h)
\]
and supported in
\[
 P_y=B(y,4\sqrt d\,h),
\]
so that $|\nabla\zeta_y|\le C_dh^{-1}$ and $|\Delta\zeta_y|\le C_dh^{-2}$. Here and below $P_y$ may be taken as an enclosing ball for the closed support, with the cutoff chosen to have support strictly inside it. Every $x\in E_{\rm rem}$ is within $\frac{\sqrt d\,h}{2}$ of a retained lattice point, so the sets $D_y$ cover $E_{\rm rem}$. The enlarged supports have overlap at most $(2+8\sqrt d)^d$, and their number is at most $C_d\left(1+\frac{R}{h}\right)^d$. If $x\in P_y$, the choice of $y$ and the support radius give
\[
 |x-a_j|\ge r(1+\delta_{n_0})-5\sqrt d\,h
 \ge r\left(1+\frac{\delta_{n_0}}{2}\right)
\]
for every $j$. Thus $B\ge 2\left(\frac{\delta_{n_0}}{2}\right)^9\Id$ on $P_y$. Also $4\sqrt d\,h<\ell$, so each $P_y$ lies in a ball of radius $\ell$. Use weight $1$ for these cutoffs. Finally, add a single cutoff that equals one on $\{|x|\ge2R\}$ and supported in $\{|x|>R\}$, with weight $1$. This cutoff and its derivatives are supported where $B=2\Id$, and it adds at most one to the overlap. Its derivative support is bounded.

The sets $D_\nu$ cover $\Omega_r$ up to a set of measure zero, while $\operatorname{tr}B$ vanishes on its complement. The first inequality in \eqref{eq:cover} follows from \eqref{eq:collar} on the inner shells and the global upper bound on $B$ elsewhere. For the second inequality, the weighted sum over the collar supports is bounded by $C_d\tr B$ by the two overlap bounds and \eqref{eq:collar}. The lattice and far-field cutoffs have weight $1$ and occur only where $\tr B$ has a positive lower bound depending on $d,n_0,g$. This proves the second inequality with the asserted uniform constant. Finally, if $N_{\mathrm{cap}}$ is the fixed number of caps, the sum of the weights is bounded by
\begin{equation*}
 J N_{\mathrm{cap}}\sum_{n\ge n_0}2^{-8n}+C_d\left(1+\frac{R}{h}\right)^d+1,
\end{equation*}
which is finite. This sum is not claimed to be independent of the geometry. Only $C_*$ must have that independence.

 \textit{Step 2: absorption of the nonlinear pressure.}
Every cutoff has $\sup_{I_0}\norm{\zeta_\nu u}_2^2\le m$ by \eqref{eq:smallmass}. If an enclosing support is used, Lemma~\ref{lem:cutoff} still holds with its $X_P$ taken over that larger set. Take $C_*\ge1$ in \eqref{eq:cover}, large enough also for the single-well construction below. Apply Lemma~\ref{lem:cutoff} with $\theta=(2C_*^2)^{-1}$, multiply by $\omega_\nu$, and sum. More precisely, using Tonelli for the nonnegative integrals gives
\[
 P_B(I)\le C_* C m^{\frac{q}{2}}\sum_\nu\omega_\nu
 +C_*^2\theta P_B(I)+C_* C\sum_\nu\omega_\nu L_{\zeta_\nu}(I).
\]
The integral $P_B(I)$ is finite on each compact time interval. The commutator sum is finite by the estimates below. Thus subtraction of the pressure term on the right is legitimate. With $m_{\mathrm p}=m_0(d,\theta)$, absorption gives
\begin{equation}\label{eq:presinter}
 P_B(I)\le C m^{\frac{q}{2}}\sum_\nu\omega_\nu + C\sum_\nu\omega_\nu L_{\zeta_\nu}(I).
\end{equation}
The coefficient to be absorbed contains no factor depending on $J$ or on the lattice mesh.

 \textit{Step 3: summability of the commutator terms.}
To estimate the last sum, write $[\Delta,\zeta]u=2\nabla\zeta\cdot\nabla u+(\Delta\zeta)u$. In a collar, \eqref{eq:collar} gives
\begin{align*}
 \omega_\nu\norm{[\Delta,\zeta_\nu]u(t)}_2
 &\le C_d r^{-1}\delta_n^{8-1-\frac{9}{2}}K_B(t)^{\frac{1}{2}}
       +C_dr^{-2}\delta_n^{8-2}\Mass^{\frac{1}{2}}\notag\\
 &= C_d r^{-1}\delta_n^{\frac{5}{2}}K_B(t)^{\frac{1}{2}}
       +C_dr^{-2}\delta_n^6\Mass^{\frac{1}{2}}.
\end{align*}
Both powers are summable over $n$, uniformly in the number of retained collar layers. In dimension one the stronger scalar lower bound even gives $\delta_n^3$ in place of $\delta_n^{\frac{5}{2}}$, but this improvement is not needed. In fact, the powers of $\delta_n$ in the two terms would be $\frac{k}{2}-2$ and $k-3$ for a profile equal to $s^k$ near zero. The choice $k=9$ gives summability even in dimensions $d\ge2$, where the ratio $\frac{\tr B}{\lambda_{\min}(B)}$ is unbounded. On the lattice supports the lower bound for $B$ gives, for each cutoff, an upper bound $C(d,g,n_0)(h^{-1}K_B^{\frac{1}{2}}+h^{-2}\Mass^{\frac{1}{2}})$. The far-field cutoff gives $C_d(R^{-1}K_B^{\frac{1}{2}}+R^{-2}\Mass^{\frac{1}{2}})$. The number of lattice cutoffs is finite. Inserting these bounds in \eqref{eq:presinter} and using $|I|\le T$ proves \eqref{eq:pressure}.

For a single unit-scale core with small total exterior mass, the lattice and far-field cutoffs can be replaced by one radial cutoff, zero for $|x-a_1|\le 1+\frac{\delta_{n_0}}{2}$ and one for $|x-a_1|\ge1+\delta_{n_0}$. Its support lies in the exterior and satisfies $B\ge2 (\frac{\delta_{n_0}}{2} )^9\Id$. Its weight is $1$ and its derivative bounds are fixed. The same comparison \eqref{eq:cover} holds, with a fixed dimensional constant that we include in $C_*$ from the start. In this case the weight sum is bounded by $1+N_{\rm cap}\sum_{n\ge n_0}2^{-8n}$; the sum of the commutators is bounded at each time by $C_d(K_B^{\frac{1}{2}}+\Mass^{\frac{1}{2}})$. Therefore \eqref{eq:presinter} gives
\[
 P_B(I)\le C_d\bigl(m^{\frac{q}{2}}+|I|\Mass^{\frac{1}{2}}\bigr)
   +C_d\int_I K_B(t)^{\frac{1}{2}}\,dt.
\]
For $|I|\le1$ the constants can be chosen without dependence on any spatial parameter or on the rescaled lifespan or energy. This establishes the final assertion.
\end{proof}

\subsection{Virial increments and weighted kinetic control}
\begin{lemma}\label{lem:virial}
Under the assumptions of Proposition~\ref{prop:pressure}, define $V(t)=\int_{\R^d}A(x)|u(t,x)|^2dx$. There is a constant $C$ independent of $a,b$ such that for every closed interval $[a,b]\subset I_0$ with $b<T$,
\begin{equation}\label{eq:increment}
 V'(b)-V'(a)\le 16\Energy(b-a)+C-2\int_a^b K_B(s)\,ds.
\end{equation}
Consequently, with a possibly larger constant $C'=C+16|\Energy|T$, for $a<t<b$ in the same interval,
\begin{equation}\label{eq:concavity}
 V(t)\ge\frac{b-t}{b-a}V(a)+\frac{t-a}{b-a}V(b)-C'\frac{(t-a)(b-t)}{b-a}.
\end{equation}
If $[a,T)\subset I_0$, then
\begin{equation}\label{eq:weightedkinetic}
 \int_a^T(T-t)K_B(t)\,dt<\infty.
\end{equation}
\end{lemma}

\begin{proof} \textit{Step 1: justification of the localized virial identity.}
For the bounded weight $A$ constructed above, the localized virial identity reads
\begin{align}
 V'(t)&=2\Ima\int_{\R^d}\overline u\,\nabla A\cdot\nabla u\,dx,\notag\\
 V''(t)&=4\int_{\R^d}(\nabla^2 A\nabla u)\cdot\nabla\overline u\,dx
 -\frac{2p}{q}\int_{\R^d}\Delta A\,|u|^q\,dx
 -\int_{\R^d}\Delta^2 A\,|u|^2\,dx.\label{eq:virialraw}
\end{align}
We justify the identity at $H^1$ regularity. Fix a compact time interval $I$ and let $u_\varepsilon$ be a spatial mollification of $u$. Then
\[
 i\partial_t u_\varepsilon+\Delta u_\varepsilon+F(u_\varepsilon)
 =R_\varepsilon,\quad R_\varepsilon=F(u_\varepsilon)-(F(u))_\varepsilon.
\]
By \eqref{eq:nonlineardifference}, $R_\varepsilon\to0$ in $L^{q'}(I\times\R^d)$, and $u_\varepsilon\to u$ in $C(I;H^1)$ and $L^q(I\times\R^d)$. Lemma~\ref{lem:persistence} also bounds $\nabla u_\varepsilon$ in $L^q$. Write $V_\varepsilon=\int A|u_\varepsilon|^2$ and $J_\varepsilon=2\Ima\int\overline{u_\varepsilon}\nabla A\cdot\nabla u_\varepsilon$, with spatial integrals over $\R^d$. The error in $V_\varepsilon'-J_\varepsilon$ is $2\Ima\int A\overline{u_\varepsilon}R_\varepsilon$. Differentiating $J_\varepsilon$ and integrating the derivative of $R_\varepsilon$ by parts gives the three main terms of \eqref{eq:virialraw}, plus
\[
 4\Rea\int_{\R^d}\overline{R_\varepsilon}\nabla A\cdot\nabla u_\varepsilon\,dx
  +2\Rea\int_{\R^d}(\Delta A)\overline{u_\varepsilon}R_\varepsilon\,dx.
\]
First insert spatial cutoffs and let them tend to one. The displayed integrals are finite, the derivatives of $A$ through order four are bounded, and all resulting boundary terms tend to zero. By H\"older's inequality the time-integrated errors are at most
\[
 C_A\norm{R_\varepsilon}_{L^{q'}(I\times\R^d)}
 \bigl(\norm{u_\varepsilon}_{L^q(I\times\R^d)}+\norm{\nabla u_\varepsilon}_{L^q(I\times\R^d)}\bigr)\longrightarrow0.
\]
The main terms converge by $C(I;H^1)$ convergence and $H^1\hookrightarrow L^q$. Passing to the limit in the two integrated identities separately yields $V'=J$ and the stated identity for $J'=V''$. The right-hand side is continuous in time. This argument requires neither a time derivative of the residual nor a second derivative of $F$. This justifies \eqref{eq:virialraw}, including for $p<1$; see also \cite{nawa99}.

 \textit{Step 2: the energy identity and the virial increment.}
Since $pd=4$ and $\nabla^2A=2\Id-B$, energy conservation rewrites the second identity as
\begin{equation}\label{eq:virial}
 V''=16\Energy-4K_B+\frac{2p}{q}\int_{\R^d}\tr B\,|u|^q\,dx-\int_{\R^d}\Delta^2A\,|u|^2\,dx.
\end{equation}
Indeed, the terms independent of $B$ are $8\norm{\nabla u}_2^2-\frac{4pd}{q}\norm u_q^q=16\Energy$. Integrating \eqref{eq:virial} and applying \eqref{eq:pressure} gives a term $C_1\frac{2p}{q}\int K_B^{\frac{1}{2}}$. Young's inequality bounds it by $2\int K_B+C_2(b-a)$. The fourth derivative term is bounded by $\Mass\norm{\Delta^2A}_\infty(b-a)$. Since $b-a\le T$, this proves \eqref{eq:increment}. For the single-well unit-scale estimate with $|I|\le1$, the constant $C$ here depends only on $d,\Mass$ and the fixed profiles, while $16\Energy(b-a)$ is retained explicitly.

  \textit{Step 3: almost-concavity and weighted kinetic control.}
For $x\in[a,t]$ and $y\in[t,b]$, discard the negative term in \eqref{eq:increment} to obtain $V'(y)-V'(x)\le C'$. Averaging gives
\[
 \frac{V(b)-V(t)}{b-t}-\frac{V(t)-V(a)}{t-a}\le C',
\]
which is \eqref{eq:concavity}. This is an integrated almost-concavity estimate, not a pointwise upper bound for $V''$. The same estimate holds for endpoints in $[0,T)$ approached from inside $I_0$, by time continuity.

If $[a,T)\subset I_0$, integrate \eqref{eq:increment} with upper endpoint $t$ over $a\le t\le b<T$. Tonelli's theorem yields
\[
 2\int_a^b(b-s)K_B(s)\,ds
 \le V(a)+(b-a)(V'(a)+C')-V(b).
\]
The right side is uniformly bounded since $A$ is bounded, mass is conserved, and $V'(a)$ is finite. Monotone convergence as $b\uparrow T$ proves \eqref{eq:weightedkinetic}.
\end{proof}

\subsection{Spatial tightness and persistence of the concentration set}
\begin{proposition}\label{prop:tight}
For every finite $T$ as in Theorem~\ref{thm:main},
\begin{equation}\label{eq:tight}
 \lim_{L\to\infty}\sup_{0\le t<T}\int_{|x|>L}|u(t,x)|^2\,dx=0.
\end{equation}
\end{proposition}

\begin{proof}
Use the unit-scale, single-well construction from Section~\ref{sec:local}, centered at the origin. Add a constant so that $A_0(0)=0$. Then $A_0(y)=|y|^2$ for $|y|\le1$, $A_0(y)\ge1$ for $|y|>1$, and $A_0$ is bounded and nonnegative. For $L>0$, introduce the rescaled solution
\[
 v_L(s,y)=L^{\frac{d}{2}}u(L^2s,Ly),\quad 0\le s<T_L=\frac{T}{L^2}.
\]
Its mass is $\Mass$, energy is $L^2\Energy$, and $\norm{\nabla v_L(0)}_2=L\norm{\nabla u_0}_2$. Write
\[
 V_L(s)=\int A_0(y)|v_L(s,y)|^2dy.
\]

Take $L$ so large that $T_L\le1$ and the initial exterior mass is less than $\frac{m_{\mathrm p}}{2}$. On any interval $[0,s]$ during which the exterior mass is at most $m_{\mathrm p}$, the unit-scale version of \eqref{eq:increment}, with its energy term retained, gives
\[
 V_L(s)\le V_L(0)+s V_L'(0)+8 L^2 \Energy s^2+C_{d,\Mass}s.
\]
Here $C_{d,\Mass}$ is independent of $L$, by the final assertion of Proposition~\ref{prop:pressure}. The initial derivative satisfies $|V_L'(0)|\le C L\sqrt \Mass\norm{\nabla u_0}_2$. Therefore for $s\le T_L$,
\begin{equation*}
 V_L(s)\le\int_{\R^d} A_0\!\left(\frac{x}{L}\right)|u_0(x)|^2dx
 +\frac{CT\sqrt \Mass\norm{\nabla u_0}_2}{L}
 +\frac{8|\Energy|T^2+C_{d,\Mass}T}{L^2}.
\end{equation*}
By dominated convergence, the right-hand side tends to zero as $L\to\infty$ and is therefore less than $\frac{m_{\mathrm p}}{2}$ for all sufficiently large $L$. Since the exterior mass is bounded by $V_L$, continuity in time rules out a first time before $T_L$ at which that mass reaches $m_{\mathrm p}$. The estimate consequently holds on all of $[0,T_L)$. Its right-hand side tends to zero uniformly in $s$, and undoing the scaling gives \eqref{eq:tight}.
\end{proof}

Set $\mu_t=|u(t,x)|^2\,dx$, and let $\mathcal C$ consist of all narrow limits of sequences $\mu_{t_n}$ with $t_n\uparrow T$. Here \textit{narrow convergence} means convergence against bounded continuous functions. Proposition~\ref{prop:tight} and conservation of the total mass imply that the family $\{\mu_t:0\le t<T\}$ is tight and relatively compact. Hence $\mathcal C$ is nonempty and compact in the narrow topology. To see closedness, choose for each measure in a convergent sequence in $\mathcal C$ a corresponding time tending sufficiently close to $T$ and a measure $\mu_t$ within an error tending to zero in a metric for the narrow topology on this tight family. Every measure in $\mathcal C$ has mass $\Mass$. Moreover, for each $L>0$, Portmanteau on the open set $\{|x|>L\}$ gives $\mu(\{|x|>L\})\le\sup_{t<T}\mu_t(\{|x|>L\})$ for every $\mu\in\mathcal C$. Thus the uniform tightness also holds on $\mathcal C$.

For each integer $k\ge1$, define
\begin{equation}\label{eq:Hk}
 H_k=\sup\{\mu(S):\mu\in\mathcal C,\ S\subset\R^d,\ \# S\le k\}.
\end{equation}
The sequence $(H_k)_{k\ge1}$ is nondecreasing and bounded above by $\Mass$.

\begin{lemma}\label{lem:Hk}
For every $k\ge1$, the supremum in \eqref{eq:Hk} is attained. Moreover, this maximality is uniform in time and in the radius of the covering balls: for every $\eta>0$, there exist $s_0<T$ and $\rho_0>0$ such that
\begin{equation}\label{eq:cap}
 \sup_{y_1,\ldots,y_k\in\R^d}\mu_t\left(\bigcup_{j=1}^k\overline B(y_j,\rho)\right)
 \le H_k+\eta,
 \quad s_0<t<T,\quad 0<\rho<\rho_0.
\end{equation}
\end{lemma}

\begin{proof}
If $H_k=0$, every singleton and every $\mu\in\mathcal C$ attain the supremum. For $H_k>0$, take a maximizing sequence $(\mu_n,S_n)$, with $\mu_n\in\mathcal C$ and $1\le\#S_n\le k$, and pad the sets by repeated points. By compactness of $\mathcal C$, after passing to a subsequence $\mu_n\rightharpoonup\mu\in\mathcal C$. For each of the finitely many centers, pass to a further subsequence so that it either converges to a point of $\mathbb R^d$ or escapes to infinity. Let $a_1,\ldots,a_\ell$ be the distinct finite limits and put $F_\varepsilon=\bigcup_{j=1}^{\ell}\overline B(a_j,\varepsilon)$. Fix $K>0$ and $\varepsilon>0$. For all sufficiently large $n$, the balls centered at the bounded centers lie in $F_\varepsilon$, while the escaping centers lie outside $B(0,K)$. Consequently,
\[
 \mu_n(S_n)\le\mu_n(F_\varepsilon)+\mu_n(\mathbb R^d\setminus B(0,K))
\]
for large $n$. Portmanteau applies to the fixed closed set $F_\varepsilon$, and uniform tightness of $\mathcal C$ controls the second term. Letting first $n\to\infty$, then $K\to\infty$ and $\varepsilon\downarrow0$, gives
\[
 H_k\le\mu(\{a_1,\ldots,a_\ell\})\le H_k.
\]
Since $H_k>0$, at least one of the finite limits exists, and the supremum is attained.

To prove the uniform estimate \eqref{eq:cap}, argue by contradiction. Then there are sequences $t_n\uparrow T$ and $\rho_n\downarrow0$, together with $k$ centers $y_{j,n}$, such that the union of the corresponding closed balls has $\mu_{t_n}$-mass greater than $H_k+\eta$. By \eqref{eq:tight}, pass to a subsequence for which $\mu_{t_n}\rightharpoonup\mu\in\mathcal C$. After another subsequence, each center either converges to a finite point or escapes to infinity. For fixed $K>0$ and $\varepsilon>0$, the balls about the bounded centers lie in $F_\varepsilon$ for large $n$, while the balls about the escaping centers lie outside $B(0,K)$. Hence the mass of their union is at most
\[
 \mu_{t_n}(F_\varepsilon)+\mu_{t_n}(\mathbb R^d\setminus B(0,K)).
\]
Portmanteau and the uniform tightness in \eqref{eq:tight}, followed by $K\to\infty$ and $\varepsilon\downarrow0$, bound the upper limit by $\mu(\{a_1,\ldots,a_\ell\})\le H_k$, a contradiction. This proves the required uniformity in both time and radius.
\end{proof}

The exterior estimate in Section~\ref{sec:terminal} has a local-mass threshold $m_{\mathrm e}(d)>0$ that depends only on the dimension and the fixed cutoff profiles. It is independent of the number and radii of the cores, which follows from the fixed overlap bound for the lattice covering and the uniform constants in \eqref{eq:strichartz} and Lemma~\ref{lem:cutoff}. Fix once and for all
\begin{equation}\label{eq:choosem}
 0<m<\min\{m_{\mathrm p},m_{\mathrm e}(d),\Mass_Q\}.
\end{equation}
Thus the thresholds in \eqref{eq:choosem} are fixed before any concentration points or geometric parameters are selected.

We now use the extremal gap to show that the same finite set persists at every sufficiently small fixed radius.

\begin{proposition}\label{prop:fixed}
There exists a nonempty finite set $S\subset\R^d$ with the following property. For every sufficiently small fixed $r>0$ there is $t_r<T$ such that, for all $t\in[t_r,T)$,
\begin{equation}\label{eq:localcaps}
 \sup_{y\in\R^d}\int_{B(y,\frac{r}{100})\cap\Omega_r}|u(t,x)|^2dx\le m,
 \quad
 \int_{t_r}^T(T-t)K_{B_r}(t)\,dt<\infty.
\end{equation}
Here $\Omega_r=\{\dist(x,S)>r\}$, and $B_r=2\Id-\nabla^2 A_r$ is the matrix constructed in \eqref{eq:variance} with this set and radius. The set $S$ does not depend on $r$.
\end{proposition}

\begin{proof} \textit{Step 1: selection of the extremal set and local smallness.}
Since $(H_k)$ is bounded and nondecreasing, its successive increments tend to zero. Choose $k\ge1$ such that $H_{k+1}-H_k<\frac{m}{32}$. Let $\mu\in\mathcal C$ and $S$ be a maximizing pair in \eqref{eq:Hk}. If $H_k>0$, remove from $S$ the points with zero $\mu$-mass. If $H_k=0$, choose any singleton, which is also maximizing. Next choose $0<\kappa<\frac{m}{32}$ and apply Lemma~\ref{lem:Hk} with $k+1$ points and $\eta=\kappa$. This gives $s_0<T$ and $\rho_0>0$.

Fix $r>0$ small enough that $B(a,2r)$, $a\in S$, are pairwise disjoint and $5r<\rho_0$. Choose $R$ large enough, using \eqref{eq:tight}, so that all the outer balls are contained in $B(0,\frac{R}{2})$ and the total mass outside $B(0,R)$ is at most $m$ for all times. The wells in \eqref{eq:variance} have the form $A_r=-c_*r^2W_r$, where
\[
 c_*=\int_0^2 2s[1-g(s-1)]ds\in[1,4],\quad
 W_r(x)=\frac1{c_*}\sum_{a\in S}\int_{\frac{|x-a|}{r}}^2 2s[1-g(s-1)]ds
\]
with each integral defined to be zero when its lower endpoint is at least $2$. Thus $0\le W_r\le1$, $W_r(a)=1$ for $a\in S$, and $1-W_r\ge\frac{1}{c_*}\ge\frac{1}{4}$ on $\Omega_r$. Put $w_r(t)=\int W_r\,d\mu_t$.

 \textit{Step 2: persistence of the selected set up to the terminal time.}
Consider the open time set $\{t\in(s_0,T):w_r(t)>H_k-\kappa\}$. On any connected component of this set and for every ball $P=B(y,\frac{r}{100})$, let $D$ be the union of the closed balls $\overline B(a,2r)$, $a\in S$, and $\overline B(y,\frac{r}{100})$. It is contained in a union of at most $k+1$ closed balls of radius $2r<\rho_0$. By \eqref{eq:cap} and the support of $W_r$,
\begin{align*}
 \tfrac14\mu_t(P\cap\Omega_r)&\le\int_D(1-W_r)\,d\mu_t
 =\mu_t(D)-w_r(t)\\
 &\le H_{k+1}-H_k+2\kappa < \frac{3m}{32}.
\end{align*}
It follows that
\[
 \sup_{y\in\R^d}\mu_t(B(y,\frac{r}{100})\cap\Omega_r)\le \frac{3m}{8}<m.
\]
This bound is uniform in $y$. By continuity in time, it also holds with a non-strict inequality at any endpoint of a component that lies in $(s_0,T)$. The far-field bound in \eqref{eq:smallmass} follows from the choice of $R$. Lemma~\ref{lem:virial} therefore gives \eqref{eq:concavity} on each component for $V_r(t)=-c_*r^2w_r(t)$, with a constant $C_r$ independent of the component.

Choose $t_i\uparrow T$ with $\mu_{t_i}\rightharpoonup\mu$. Since $\int W_r\,d\mu\ge\mu(S)=H_k$, eventually $w_r(t_i)>H_k-\frac{\kappa}{2}$. Suppose no component extends to $T$. After passing to a subsequence, the components $(l_i,b_i)$ containing these times are distinct. Since $b_i>t_i$ and $t_i\uparrow T$, we have $b_i\to T$. Also $l_i\to T$: otherwise, for some $s<T$ infinitely many of these disjoint intervals would contain $s$ while their selected points lie to the right of $s$, which is impossible. Their lengths therefore tend to zero (the intervals are disjoint and lie in the finite interval $(s_0,T)$). For large $i$, both endpoints lie in $(s_0,T)$. For each fixed center $y$, continuity in time passes the local-mass bound to both endpoints; since the bound is the same for every $y$, taking the supremum preserves it. Thus the pressure estimate and \eqref{eq:concavity} apply on $[l_i,b_i]$. Continuity of $w_r$ gives
\[
 w_r(l_i)=w_r(b_i)=H_k-\kappa,
 \quad w_r(t_i)>H_k-\frac{\kappa}{2}.
\]
Apply \eqref{eq:concavity} to $l_i<t_i<b_i$. It gives
\[
 V_r(t_i)\ge-c_*r^2(H_k-\kappa)-\tfrac14C_r(b_i-l_i).
\]
The definition of $t_i$ gives instead $V_r(t_i)<-c_*r^2(H_k-\kappa)-c_*r^2\frac{\kappa}{2}$. Since $r,\kappa$ are fixed and $b_i-l_i\to0$, this is impossible. A component must therefore extend to $T$. Choose $t_r$ in it. Then \eqref{eq:smallmass} holds on $[t_r,T)$, and \eqref{eq:weightedkinetic} gives the second assertion of \eqref{eq:localcaps}.

The order in which the parameters are chosen is essential. First, the dimension-dependent threshold $m$ is fixed. Next, $k$ and the maximizing pair $(\mu,S)$ are selected, and only then are $s_0$ and $\rho_0$ chosen from Lemma~\ref{lem:Hk}. For each sufficiently small fixed $r$, the argument produces a time $t_r$; neither $C_r$ nor $t_r$ is required to be uniform as $r\downarrow0$. The maximizing pair is unchanged, so the same set $S$ works for every such radius.
\end{proof}

\section{Exterior regularity and terminal mass decomposition}\label{sec:terminal}
We now combine the weighted kinetic bound with the small local-mass condition to control the critical spacetime norm away from the fixed set. The weighted kinetic bound alone is not sufficient. The argument uses the diagonal admissible pair $(q,q)$, which is $(6,6)$ when $d=1$, and uniform estimates for frequency cutoffs at every positive frequency.

\subsection{Two-sided frequency decomposition and exterior spacetime integrability}
Fix a real radial function $\varphi\in C_c^\infty(\R^d)$ with $0\le\varphi\le1$, equal to one on $|\xi|\le1$ and zero on $|\xi|\ge2$. For $N>0$, denote by $P_{\le N}$ the multiplier $\varphi\!\left(\frac{\xi}{N}\right)$ and put $P_{>N}=1-P_{\le N}$. Both $P_{\le N}$ and $P_{>N}$ are smooth frequency cutoffs rather than orthogonal projections.

\begin{lemma}\label{lem:kernel}
For every $N>0$, $z\ne0$, and $\tau\in\R$ satisfying $8|\tau|N\le |z|$, the kernel of $\U(\tau)P_{\le N}$ satisfies, for every multi-index $\alpha$ and integer $A\ge0$,
\begin{equation}\label{eq:nonstat}
 |\partial_z^\alpha K_N(\tau,z)|
 \le C_{d,\alpha,A}N^{d+|\alpha|}(1+N|z|)^{-A}.
\end{equation}
In particular, with $A=d+|\alpha|$,
\begin{equation}\label{eq:nonstatuniform}
 |\partial_z^\alpha K_N(\tau,z)|\le C_{d,\alpha}|z|^{-d-|\alpha|}.
\end{equation}
The constants remain uniform as $N\downarrow0$ and as $\tau\to0$. In addition, for every $1\le s\le\infty$,
\begin{equation}\label{eq:uniformmult}
 \sup_{N>0}\bigl(\norm{P_{\le N}f}_{L^s}+\norm{P_{>N}f}_{L^s}\bigr)
 \le C_d\norm f_{L^s}.
\end{equation}
In \eqref{eq:uniformmult}, the supremum is taken outside the spatial norm.
\end{lemma}

\begin{proof}
Writing the kernel as a Fourier integral gives
\[
 K_N(\tau,z)=(2\pi)^{-d}\int_{\R^d} e^{i(z\cdot\xi-\tau|\xi|^2)}\varphi\!\left(\frac{\xi}{N}\right)d\xi.
\]
After taking $\alpha$ derivatives and setting $\xi=N\omega$, the amplitude is $N^{d+|\alpha|}(i\omega)^\alpha\varphi(\omega)$. The phase is $\lambda\Phi(\omega)$, where
\[
 \lambda=N|z|,\quad \Phi(\omega)=\frac{z}{|z|}\cdot\omega-\frac{\tau N}{|z|}|\omega|^2.
\]
On the support of $\varphi$, $|\nabla_\omega\Phi|\ge\frac{1}{2}$ and all derivatives of positive order needed in integration by parts are bounded independently of $\tau,N,z$. For $\lambda\ge1$, repeated integration by parts with $(i\lambda)^{-1}|\nabla\Phi|^{-2}\nabla\Phi\cdot\nabla_\omega$ proves the stated decay. For $0<\lambda<1$ the absolute value bound on the amplitude suffices. Combining these estimates gives \eqref{eq:nonstat}; \eqref{eq:nonstatuniform} follows by comparing the powers of $N|z|$.

The kernel of $P_{\le N}$ is $N^d\check\varphi(Nx)$, up to Fourier normalization. Its $L^1$ norm is independent of $N$. Young's convolution inequality proves the estimate for $P_{\le N}$, and $P_{>N}=1-P_{\le N}$ gives the other estimate. This proves \eqref{eq:uniformmult}. In the applications, only one value of $N$ is used at each time. Thus no pointwise maximal-multiplier estimate is required.
\end{proof}

Fix $r_0>0$ and $0<\delta_0\le1$ such that $r_0\le2\delta_0$ and the closed balls $\overline B(a_j,r_0+2\delta_0)$ are pairwise disjoint. In particular, the supports $\overline B(a_j,2r_0)$ of the variance wells are disjoint. In this section $\Omega_s=\{x:\dist(x,S)>s\}$ for $r_0\le s\le r_0+\delta_0$. Assume that on $[t_0,T)$ the following conditions hold for some fixed $\ell,L>0$:
\begin{align}
 &\sup_{t\ge t_0,\,t<T}\sup_{y\in\R^d}\int_{B(y,\ell)\cap\Omega_{r_0}}|u(t,x)|^2dx\le m,\label{eq:extmass}\\
 &\sup_{t\ge t_0,\,t<T}\int_{|x|>L}|u(t,x)|^2dx\le m,\quad B(a_j,r_0+2\delta_0)\subset B(0,\frac{L}{2}).\label{eq:exttail}
\end{align}
Suppose also that a bounded symmetric nonnegative matrix $B$ satisfies, for some $b_0>0$ and $\kappa_0>0$,
\begin{align}
 W_T&=\int_{t_0}^T(T-t)K_B(t)\,dt<\infty,\label{eq:extkin}\\
 B(x)&\ge b_0\delta^{\kappa_0}\Id\quad(x\in\Omega_{r_0+\frac{\delta}{4}},\ 0<\delta\le\delta_0).\label{eq:extcoercive}
\end{align}
For the matrix constructed in Proposition~\ref{prop:fixed}, condition \eqref{eq:extcoercive} follows from \eqref{eq:eigenvalues} and \eqref{eq:vanishing}, with $\kappa_0=9$ in every dimension and with $b_0$ depending on $r_0$ and the profile. The local-mass threshold obtained below depends only on $d$ and the fixed cutoff profiles. In particular, it is independent of $b_0$, $\kappa_0$, and the remaining geometric parameters.

Set $h_\ell=\frac{\ell}{20\sqrt d}$. Let $Q_\nu$ be the axis-parallel cubes of side length $h_\ell$, centered at points of the lattice $h_\ell\mathbb Z^d$, that meet $\overline B(0,3L)$. Write $x_\nu$ for the center of $Q_\nu$. Fix a radial cutoff $\eta$ with $0\le\eta\le1$, $\eta=1$ on $B(0,\frac{1}{2})$ and $\supp\eta\subset B(0,1)$, and set
\[
 \eta_\nu(x)=\eta\!\left(\frac{x-x_\nu}{\ell}\right).
\]
Since $\operatorname{diam} Q_\nu=\frac{\ell}{20}$, the cutoff $\eta_\nu$ equals one on a neighborhood of $Q_\nu$. Its derivative support is at distance at least $\frac{19\ell}{40}$ from $Q_\nu$. The supports have overlap at most a constant $N_d$ depending only on $d$ (for example, $N_d=(2+40\sqrt d)^d$ is sufficient). The number of cubes is finite and may depend on $\frac{L}{\ell}$. Add one exterior block $Q_\infty=\{|x|\ge3L\}$, with a cutoff $\eta_\infty$ that vanishes for $|x|\le L$ and equals one for $|x|\ge2L$. Its derivatives have bounded support separated from $Q_\infty$ by at least $L$. Adding this block increases the input overlap by at most one.

Fix $r_0\le r<R\le r_0+\delta_0$ and set $\delta=R-r$. Choose a smooth cutoff $0\le\zeta\le1$ that vanishes on $\bigcup_jB(a_j,r+\frac{\delta}{4})$ and equals one on $\Omega_{r+\frac{\delta}{2}}$. Its first and second derivatives are bounded by $C_d\delta^{-1}$ and $C_d\delta^{-2}$, respectively. Construct it radially around each center and set it equal to one elsewhere, using the disjointness of the enlarged balls. In the region where its radial derivatives are nonzero the radial variable is at least $r+\frac{\delta}{4}\ge\frac{\delta}{4}$, so the radial Hessian terms satisfy the same $C_d\delta^{-2}$ bound. Define
\begin{align*}
 z_\nu=\eta_\nu\zeta u,\quad E_\nu =Q_\nu\cap\Omega_R,\quad E_\nu^* =\supp\eta_\nu\cap\Omega_r,\quad G_\nu =-\eta_\nu\zeta F(u), \quad H_\nu =[\Delta,\eta_\nu\zeta]u.
\end{align*}
Then 
$$
(i\partial_t+\Delta)z_\nu=G_\nu+H_\nu, \quad \mathrm{and} ~z_\nu=u~ \mathrm{on} ~E_\nu.
$$ 
Conditions \eqref{eq:extmass} and \eqref{eq:exttail} imply $\norm{z_\nu(t)}_2^2\le m$. Moreover, the support of $z_\nu$ and the coefficient supports in $H_\nu$ lie outside the balls of radius $r+\frac{\delta}{4}$. Thus \eqref{eq:extcoercive} yields
\begin{equation}\label{eq:kineticcomm}
 \norm{\nabla z_\nu(t)}_2+\norm{H_\nu(t)}_2\le C\delta^{-P}(1+K_B(t)^{\frac{1}{2}}).
\end{equation}
For \eqref{eq:kineticcomm} one may take $P_0=\max\{2,1+\frac{\kappa_0}{2}\}$ in place of $P$: the term with one derivative of $u$ costs at most $C\delta^{-1-\frac{\kappa_0}{2}}K_B^{\frac{1}{2}}$, and the other terms cost at most $C\delta^{-2}$. Here and below $P<\infty$ denotes a fixed exponent, which may be enlarged finitely many times, and $C$ is allowed to depend on $d,\Mass,T,r_0,\delta_0,\ell,L,J,b_0,\kappa_0$ and the fixed profiles. Neither $C$ nor $P$ depends on the time endpoints or on $r,R$. The observation set is separated from the supports of the cutoff derivatives:
\begin{equation*}
 \dist(E_\nu,\supp\nabla(\eta_\nu\zeta)\cup\supp\Delta(\eta_\nu\zeta))\ge g_\delta,
 \quad g_\delta=c_d\min(\delta,\ell,L),
\end{equation*}
where $c_d>0$ can be chosen sufficiently small. Indeed, derivatives of $\zeta$ occur strictly inside balls of radius $r+\frac{\delta}{2}$, whereas points of $E_\nu$ are outside the balls of radius $R$. Derivatives of $\eta_\nu$ are separated by construction. The derivative supports are bounded, including for the far-field block. Their volumes admit a common upper bound depending on the fixed geometry.

\begin{lemma}\label{lem:block}
For any compact interval $\mathcal I=[a,b]\subset[t_0,T)$, set
\[
 X_\nu(r;\mathcal I)=\int_{\mathcal I}\int_{E_\nu^*}|u|^q\,dx\,dt,\quad
 W_b(\mathcal I)=\int_a^b(b-t)K_B(t)\,dt.
\]
Then
\begin{equation}\label{eq:block}
 \norm{u}_{L^q(\mathcal I\times E_\nu)}
 \le C_d\bigl(\sqrt m+X_\nu(r;\mathcal I)^{\frac{1}{q'}}\bigr)
       +C\delta^{-P}\bigl(|\mathcal I|+W_b(\mathcal I)^{\frac{1}{2}}\bigr).
\end{equation}
The constant $C_d$ in the first two terms is independent of the cutoff derivatives, the spatial geometry, the matrix $B$, and the number of cores.
\end{lemma}

\begin{proof}
\textit{Step 1: backward propagation of the low-frequency free and nonlinear terms.}
Assume $a<b$ and abbreviate $z=z_\nu$, $G=G_\nu$, $H=H_\nu$, $g=g_\delta$. Put
\[
 h_n=2^{-n-1}(b-a),\quad I_n=[b-2h_n,b-h_n],\quad
 c=\frac{g}{100},\quad N_n=\frac{c}{h_n},\quad n=0,1,\ldots.
\]
These intervals partition $[a,b)$ up to endpoints. On $I_n$, we represent the low-frequency part $P_{\le N_n}z$ backward from $b$ and the high-frequency part $P_{>N_n}z$ forward from an earlier time.

For the backward representation, write the free term and the contribution of $G$ as the spacetime functions
\[
 f_0(t)=\U(t-b)z(b),\quad f_G(t)=\int_t^b\U(t-s)G(s)\,ds,
\]
The Duhamel formula contains the factor $i$ multiplying the second term. By the backward form of \eqref{eq:strichartz},
\[
 \norm{f_0}_{L^q(\mathcal I\times\R^d)}+\norm{f_G}_{L^q(\mathcal I\times\R^d)}
 \le C_d\bigl(\sqrt m+\norm G_{L^{q'}(\mathcal I\times\R^d)}\bigr).
\]
For almost every $t\in I_n$, apply \eqref{eq:uniformmult} in $L_x^q$ to $(f_0+if_G)(t)$. The bound is uniform in $n$, and integration over the disjoint intervals $I_n$ gives
\begin{equation}\label{eq:lowfree}
 \left(\sum_{n\ge0}\norm{P_{\le N_n}(f_0+if_G)}_{L^q(I_n\times E_\nu)}^q\right)^{\frac{1}{q}}
 \le C_d\bigl(\sqrt m+X_\nu(r;\mathcal I)^{\frac{1}{q'}}\bigr).
\end{equation}
We used $\norm G_{L^{q'}}\le X_\nu(r;\mathcal I)^{\frac{1}{q'}}$.

 \textit{Step 2: the low-frequency commutator.}
For $t\in I_n$, $s\in[t,b]$, one has $|t-s|N_n\le2c$. If $x\in E_\nu$ and $y$ is in the spatial derivative support, then $|x-y|\ge g$. Thus $8|t-s|N_n\le16c<g$, so Lemma~\ref{lem:kernel} applies uniformly, regardless of whether $N_n$ is larger or smaller than one. Write $a_\nu=\eta_\nu\zeta$. The exact identity
\[
 H=2\operatorname{div}(u\nabla a_\nu)-u\Delta a_\nu
\]
permits moving the derivative onto the kernel. The coefficient functions $u\nabla a_\nu$ and $u\Delta a_\nu$ have $L^1_x$ norms bounded by $C\delta^{-P}$. This follows from the bounded volumes of their supports, the cutoff derivative estimates, and $\norm{u(t)}_2=\sqrt \Mass$. For $|\alpha|\le1$, \eqref{eq:nonstatuniform} gives, for every such source point $y$,
\[
 \norm{\one_{\{|x-y|\ge g\}} |x-y|^{-d-|\alpha|}}_{L^q_x}
 \le C_{d,q,\alpha}g^{-d-|\alpha|+\frac{d}{q}}.
\]
Minkowski's inequality yields
\begin{equation}\label{eq:lowH}
 \left\|\int_t^b\U(t-s)P_{\le N_n}H(s)\,ds\right\|_{L^q(E_\nu)}\le C\delta^{-P}(b-t).
\end{equation}
Since $\ell,L,\delta_0$ are fixed, $g_\delta\ge c_*\delta$ for a constant $c_*>0$. In the divergence term the coefficient has $L^1_x$ norm at most $C\delta^{-1}$, and in the zeroth-order term it is at most $C\delta^{-2}$. The spatial kernel bounds therefore permit $P=d+2-\frac{d}{q}$ in \eqref{eq:lowH}. The same estimate applies when $E_\nu$ is unbounded, since the spatial kernel norm above is taken over all of $\R^d$. Integrating in time on the disjoint intervals gives $C\delta^{-P}|\mathcal I|^{1+\frac{1}{q}}\le C_T\delta^{-P}|\mathcal I|$.

 \textit{Step 3: forward propagation of the high frequencies.}
We next estimate the high frequencies. Set $s_0=a$. For each $n\ge1$, choose $s_n\in I_{n-1}$ so that
\begin{equation*}
 h_n^2 K_B(s_n)\le C\int_{I_{n-1}}(b-t)K_B(t)\,dt.
\end{equation*}
This follows by averaging, since $|I_{n-1}|=2h_n$ and $2h_n\le b-t\le4h_n$ there. The multiplier bound $\norm{P_{>N}v}_2\le C N^{-1}\norm{\nabla v}_2$ holds for every $N>0$. By \eqref{eq:kineticcomm}, for $n\ge1$,
\begin{equation}\label{eq:highinitial}
 \norm{P_{>N_n}z(s_n)}_2
 \le C\delta^{-P}\left(h_n+\left[\int_{I_{n-1}}(b-t)K_B(t)\,dt\right]^{\frac{1}{2}}\right).
\end{equation}
The factor $c^{-1}$ is bounded by $C\delta^{-1}$, so $P=P_0+1$ suffices in this estimate. For $n=0$, use $\norm{P_{>N_0}z(a)}_2\le\sqrt m$ directly. Write $J_n=I_{n-1}\cup I_n$ for $n\ge1$ and $J_0=I_0$. By Cauchy--Schwarz and \eqref{eq:kineticcomm},
\begin{equation*}
 \norm H_{L^1_tL^2_x(J_n)}\le C\delta^{-P}\left(h_n+\left[\int_{J_n}(b-t)K_B(t)\,dt\right]^{\frac{1}{2}}\right),
\end{equation*}
where $\int_{J_0}(b-t)^{-1}dt=\log2$ and, for $n\ge1$, $\int_{J_n}(b-t)^{-1}dt=\log4$. The high-frequency Duhamel formula starts at $s_n$ and is propagated forward on $I_n$; its source contribution is supported in $J_n$. Apply \eqref{eq:strichartz} to its three terms. The multipliers $P_{>N_n}$ are uniformly bounded on $L^{q'}$ and $L^2$ for all $N_n>0$. In particular the coefficient of the nonlinear source is independent of $N_n$. For $n=0$, the initial term costs at most $C_d\sqrt m$; for $n\ge1$, the initial terms are bounded by \eqref{eq:highinitial}.

 \textit{Step 4: summation over the time blocks.}
The intervals $J_n$ have overlap at most two almost everywhere. Write $D_n=\int_{J_n}(b-t)K_B(t)dt$ and $L_n=\int_{J_n}\int_{\R^d}|G|^{q'}dx\,dt$. Since $\frac{q}{2}>1$ and $\frac{q}{q'}>1$, we have
\[
 \left(\sum_nD_n^{\frac{q}{2}}\right)^{\frac{1}{q}}\le(2W_b(\mathcal I))^{\frac{1}{2}},\quad
 \left(\sum_n L_n^{\frac{q}{q'}}\right)^{\frac{1}{q}}\le2^{\frac{1}{q'}}\norm G_{L^{q'}(\mathcal I\times\R^d)}.
\]
In addition, $(\sum_n h_n^q)^{\frac{1}{q}}\le b-a$. Thus the weighted kinetic integral controls every high-frequency free term with $n\ge1$. The initial term on the first block costs only $C_d\sqrt m$ and appears only once. Combining the high-frequency estimates with \eqref{eq:lowfree} and \eqref{eq:lowH} proves \eqref{eq:block}, for example with
\[
 P=\max\{P_0+1,d+2-\frac{d}{q}\}.
\]
Every estimate is applied on a compact time interval. In particular, the argument does not use terminal data at $T$.
\end{proof}

\begin{proposition}\label{prop:ext}
There exists $m_{\mathrm e}(d)>0$, depending only on $d$ and the fixed cutoff profiles, such that conditions \eqref{eq:extmass}--\eqref{eq:extcoercive} with $m\le m_{\mathrm e}(d)$ imply
\begin{equation}\label{eq:extLq}
 u\in L^q([t_0,T)\times\Omega_R)\quad\text{for every }R>r_0.
\end{equation}
\end{proposition}

\begin{proof}
\textit{Step 1: time subdivision on each spatial block.}
Fix a compact interval $I\subset[t_0,T)$. We use the localized two-frequency estimate of Lemma~\ref{lem:block} on each spatial block. For each $\nu$, partition $I$ into consecutive intervals $J$ such that $X_\nu(r;J)\le\sigma^q$, with equality except possibly on the last interval. There are at most $1+\sigma^{-q}X_\nu(r;I)$ intervals. Apply \eqref{eq:block} on each interval with its own right endpoint, raise to the power $q$, and sum. As $(1+p)q'=q$, $X_\nu(r;J)^{\frac{q}{q'}}\le\sigma^{pq}X_\nu(r;J)$. Also
\[
 \sum_J W_{\sup J}(J)\le W_T,\quad \sum_J |J|^q\le |I|^q.
\]
Because $\frac{q}{2}>1$, $\sum_J W_{\sup J}(J)^{\frac{q}{2}}\le W_T^{\frac{q}{2}}$, we arrive
\begin{align}
 \int_I\int_{E_\nu}|u|^q\,dx\,dt
 &\le C_d(m^{\frac{q}{2}}\sigma^{-q}+\sigma^{pq}) X_\nu(r;I)
 +C_d m^{\frac{q}{2}}+C\delta^{-P}(|I|^q+W_T^{\frac{q}{2}}).\label{eq:adaptive}
\end{align}
 \textit{Step 2: summation over the spatial covering and uniform absorption.}
We may increase $P$ after raising \eqref{eq:block} to the power $q$. Importantly, only the additive terms pay the geometry-dependent constants. The number of spatial blocks is finite and fixed for all $r,R$. By the fixed lattice spacing in the construction of $\eta_\nu$, at most $N_d$ bounded-block input sets contain any point; the single far-field input set adds at most one. Thus the input sets $E_\nu^*$ have overlap at most $N_d+1$, independently of the number of cubes. Summing \eqref{eq:adaptive} over the covering blocks gives, for $X(s;I)=\int_I\int_{\Omega_s}|u|^qdx\,dt$,
\begin{equation}\label{eq:nested}
 X(R;I)\le \theta X(r;I)+C_0(R-r)^{-P},\quad
 \theta=(N_d+1)C_d(m^{\frac{q}{2}}\sigma^{-q}+\sigma^{pq}).
\end{equation}
The constant $C_0$ may depend on the fixed geometry and $W_T$, but is independent of $r,R$ and the endpoints of $I$. The factor $N_d+1$ explicitly includes the far-field block. With $D_d=(N_d+1)C_d$, it suffices to take
\[
 \sigma=\min\{1,(4D_d)^{-\frac{1}{pq}}\},\quad
 m_{\mathrm e}(d)=\min\{1,\sigma^2(4D_d)^{-\frac{2}{q}}\}.
\]
Then $\theta\le\frac{1}{2}$. This verifies the asserted independence of the threshold used in \eqref{eq:choosem}: $m_{\mathrm e}(d)>0$ for each fixed dimension and is independent of the geometry, $b_0$, and $\kappa_0$. No uniform lower bound over all dimensions is asserted. One can use the exponent $q\max\{P_0+1,d+2-\frac{d}{q}\}$ in \eqref{eq:nested}, after adjusting its additive constant.

 \textit{Step 3: iteration over nested exterior regions.}
Fix $R\in(r_0,r_0+\delta_0]$ and put $R_n=r_0+\frac{R-r_0}{n+1}$. Apply \eqref{eq:nested} successively to $R_n,R_{n+1}$. For every integer $N\ge1$,
\begin{align*}
 X(R;I)&\le 2^{-N}X(R_N;I) +C_0(R-r_0)^{-P}\sum_{n=0}^{N-1}2^{-n}((n+1)(n+2))^P.
\end{align*}
For each fixed compact interval $I$, the full-space critical spacetime integral is finite. Hence the first term tends to zero as $N\to\infty$. The sum is convergent. Therefore $X(R;I)$ has a bound independent of the right endpoint of $I$. Taking $I=[t_0,b]$ and letting $b\uparrow T$ proves \eqref{eq:extLq} by monotone convergence. The assertion for larger $R$ follows by inclusion. In particular, the argument does not assume in advance that the exterior critical norm is finite on the full terminal interval.
\end{proof}

\subsection{Local smoothing, terminal trace, and completion of the proof}
Fix a sufficiently small $r_0$ and set $\delta_0=\frac{r_0}{2}$, decreasing $r_0$ if necessary so that $\delta_0\le1$ and the closed balls $\overline B(a_j,2r_0)$ are pairwise disjoint. Apply Proposition~\ref{prop:fixed}. By uniform tightness, choose $L$ so large that $\overline B(a_j,2r_0)\subset B(0,\frac{L}{2})$ for every $j$ and the tail bound in \eqref{eq:exttail} holds uniformly in time. For $B=B_{r_0}$, conditions \eqref{eq:extcoercive} and \eqref{eq:extkin} follow from \eqref{eq:eigenvalues} and \eqref{eq:localcaps}. Since the selected set $S$ is independent of $r_0$, given $\rho>0$ we may choose $r_0<\frac{\rho}{2}$. The matrix $B_{r_0}$ is then uniformly positive definite on $\Omega_\rho$. Proposition~\ref{prop:ext}, the weighted kinetic bound, and the local $H^1$ theory on compact initial time intervals yield
\begin{equation}\label{eq:exteriorpair}
 \int_0^T\int_{\Omega_\rho}|u|^q\,dx\,dt<\infty,
 \quad \int_0^T(T-t)\int_{\Omega_\rho}|\nabla u|^2\,dx\,dt<\infty
 \quad(\rho>0).
\end{equation}

Let $\psi\in C_c^\infty(\R^d\setminus S)$. The equation shows that $\frac{d}{dt}\langle u,\psi\rangle$ belongs to $L^1(0,T)$. For the Laplacian term, transfer derivatives to $\psi$ and use the uniform $L^2$ bound. The nonlinear term is integrable by \eqref{eq:exteriorpair} and H\"older's inequality on the compact support of $\psi$. Since $S$ is finite, these test functions are dense in $L^2(\R^d)$. The uniform mass bound therefore gives a unique $u^*\in L^2(\R^d)$ such that
\begin{equation}\label{eq:weaktrace}
 u(t)\rightharpoonup u^*\quad\text{in }L^2\quad(t\uparrow T).
\end{equation}

We next record the local smoothing estimate and the inhomogeneous bounds required in the terminal argument. The formulation treats the low-frequency contribution explicitly and is uniform with respect to the endpoints of the time interval.

\begin{lemma}\label{lem:smoothing}
For every $\chi\in C_c^\infty(\R^d)$ and finite interval $I$ of length at most $T$,
\begin{equation}\label{eq:localsmooth}
 \norm{\chi\U(t)f}_{L_t^2H_x^{\frac{1}{2}}(I)}\le C_{d,\chi,T}\norm f_2.
\end{equation}
If $G\in L^{q'}(I\times\R^d)$, its forward or backward Duhamel integral belongs locally to $L_t^2H_x^{\frac{1}{2}}(I)$, with bound $C_{d,\chi,T}\norm G_{L^{q'}}$ after multiplication by $\chi$. If $H\in L_t^2H_x^{-\frac{1}{2}}(I)$ is supported for almost every time in a fixed compact set $K\subset\R^d$, then
\begin{equation}\label{eq:dualsmooth}
 \left\|\int_{\inf I}^t\U(t-s)H(s)ds\right\|_{\X(I)}
 \le C_{d,K,T}\norm H_{L_t^2H_x^{-\frac{1}{2}}(I)}.
\end{equation}
The analogous estimate holds for the backward Duhamel operator. The constants are uniform over all subintervals of $(0,T)$.
\end{lemma}

\begin{proof} \textit{Step 1: the homogeneous local smoothing estimate.}
We first prove the homogeneous half-derivative estimate underlying \eqref{eq:localsmooth}. Decompose frequency space, up to a null set, into $2d$ measurable sectors. On each sector, one coordinate $\xi_j$ has a fixed sign and satisfies $|\xi_j|\ge\frac{|\xi|}{\sqrt d}$. The corresponding $L^2$ projections are bounded. When $d=1$, these are the positive and negative frequency half-lines, and the change of variables below is simply $\xi\mapsto\xi^2$. At fixed $x_j$, the change of variables $(\xi_j,\xi')\mapsto(|\xi|^2,\xi')$ is one-to-one on the sector and has Jacobian $2|\xi_j|$. Plancherel's theorem in $(t,x')$ applied to the free evolution therefore gives
\[
 \sup_{x_j\in\R}\norm{|D_{x_j}|^{\frac{1}{2}}\U(t)f_j}_{L^2(\R_t\times\R^{d-1}_{x'})}\le C_d\norm{f_j}_2
\]
for sector-localized data $f_j$. To recover the full half derivative, introduce on each sector the multiplier $R_j$ with symbol $\frac{|\xi|^{\frac{1}{2}}}{|\xi_j|^{\frac{1}{2}}}$. It is bounded on $L^2$ by the sector condition, preserves the sector, and satisfies
\[
 |D|^{\frac{1}{2}}\U(t)f_j=|D_{x_j}|^{\frac{1}{2}}\U(t)R_jf_j.
\]
Thus the same local estimate holds with $|D|^{\frac{1}{2}}$ in place of $|D_{x_j}|^{\frac{1}{2}}$. Integrating over the bounded projection of $\supp\chi$ onto the $x_j$ axis, multiplying by $\chi$, and summing over the sectors give $\norm{\chi|D|^{\frac{1}{2}}\U(t)f}_{L^2(\R\times\R^d)}\le C_{d,\chi}\norm f_2$. An $L^2$ approximation extends the estimate from smooth frequency-localized data to arbitrary data. The commutator $[|D|^{\frac{1}{2}},\chi]$ is $L^2$ bounded: its singular integral kernel is bounded in absolute value by a constant times $\min(|x-y|,1)|x-y|^{-d-\frac{1}{2}}$, which has integrable majorant in both variables. This follows from the usual singular integral representation of the fractional Laplacian, or directly from the Fourier multiplier. The free flow conserves the $L^2$ norm, so the commutator term and the undifferentiated local $L^2$ term are bounded by $C_\chi\sqrt T\norm f_2$. This establishes \eqref{eq:localsmooth} on every finite interval, in agreement with the local smoothing theorem \cite{smoothing}. The argument requires no global-in-time estimate for the undifferentiated term.

 \textit{Step 2: sources in $L^{q'}_{t,x}$.}
For $G\in L^{q'}(I\times\R^d)$, the dual homogeneous Strichartz estimate gives
\[
 \left\|\int_I\U(-s)G(s)\,ds\right\|_2
 \le C_d\norm{G}_{L^{q'}(I\times\R^d)}.
\]
Composing this estimate with the homogeneous smoothing bound controls the full time integral after multiplication by $\chi$. The Christ--Kiselev lemma \cite{ck}, with input time exponent $q'$ and output exponent $2$, gives the retarded and advanced operators. Here the spatial Banach spaces are $L_x^{q'}$ and $H_x^{\frac{1}{2}}$, and the required strict inequality $q'<2$ holds in every finite dimension. Approximation by smooth sources identifies these operators with the usual Duhamel integrals; dual Strichartz gives continuity in $L^2$. This proves the inhomogeneous smoothing assertion for sources in $L^{q'}_{t,x}$.

 \textit{Step 3: compactly supported sources in $L_t^2H_x^{-\frac{1}{2}}$.}
Now let $H\in L_t^2H_x^{-\frac{1}{2}}$ be supported in a fixed compact set $K$. Choose $\vartheta\in C_c^\infty$ equal to one near $K$. Pairing with an arbitrary $f\in L^2$ and inserting $\vartheta$ on the free solution gives
\begin{equation}\label{eq:duality}
 \left\|\int_J\U(-s)H(s)\,ds\right\|_2\le C_{d,K,T}\norm H_{L_t^2H_x^{-\frac{1}{2}}(J)}
\end{equation}
for every subinterval $J$ of $I$. Estimate \eqref{eq:duality} follows from \eqref{eq:localsmooth} and the $H^{-\frac{1}{2}}$--$H^{\frac{1}{2}}$ duality. We define the integral first through this pairing. The source space is the closed subspace of $H^{-\frac{1}{2}}$ consisting of distributions supported in $K$, so time restriction preserves its membership. Apply \eqref{eq:duality} on $[\inf I,t]$ for the $L_t^\infty L_x^2$ bound in \eqref{eq:dualsmooth}. For the $L^q$ bound, compose \eqref{eq:duality} over all of $I$ with the homogeneous Strichartz estimate and then apply Christ--Kiselev, now with $2<q$. To justify the integral representation for distributional sources, take a fixed $\vartheta_1\in C_c^\infty$ equal to one on a neighborhood of $K$ and set $H_N=\vartheta_1P_{\le N}H$. Smooth multiplication on $H^{-\frac{1}{2}}$ and strong convergence of the Fourier cutoffs give $H_N\to H$ in $L_t^2H_x^{-\frac{1}{2}}$ by dominated convergence; here $\vartheta_1H=H$. For fixed $N$ the approximants are in $L^2_tL^2_x$ and have support in the same enlarged compact set. The preceding dual estimate and Christ--Kiselev bound apply to these approximants with constants for that fixed enlarged set, not depending on $N$. Applying the estimates also to differences shows convergence of their retarded integrals in $C_tL^2_x\cap L^q_{t,x}$; the limit is the integral defined by \eqref{eq:duality}, or equivalently by the equation in distributions. The same approximation argument applies to the backward time triangle. The time-restriction estimate and absolute continuity of the source norm give continuity with respect to the time endpoints. No time-truncation theorem with equal input and output time exponents is used. The same estimates hold for the backward Duhamel operator, and the lemma follows.
\end{proof}

\begin{proposition}\label{prop:half}
For every $\chi\in C_c^\infty(\R^d\setminus S)$,
\begin{equation}\label{eq:half}
 \chi u\in L^2((0,T);H^{\frac{1}{2}}(\R^d)).
\end{equation}
\end{proposition}

\begin{proof} \textit{Step 1: reduction to a linear terminal-value problem.}
Choose a real $\phi\in C_c^\infty(\R^d\setminus S)$ equal to one on a neighborhood of $\supp\chi$. Let $v$ solve the linear inhomogeneous equation with terminal value and source
\[
 (i\partial_t+\Delta)v=-\phi F(u),\quad v(T)=\phi u^*.
\]
The source belongs to $L^{q'}((0,T)\times\R^d)$ by \eqref{eq:exteriorpair}. The backward Strichartz estimate and Lemma~\ref{lem:smoothing} give $v\in C([0,T];L^2)$ and $\chi v\in L^2((0,T);H^{\frac{1}{2}})$.

 \textit{Step 2: the low-frequency estimate from the terminal endpoint.}
Set $z=\phi u-v$. It is bounded in $L_t^\infty L_x^2$ and has weak terminal value zero by \eqref{eq:weaktrace}. Its source is
\[
 (i\partial_t+\Delta)z=2\operatorname{div}(u\nabla\phi)-u\Delta\phi.
\]
The derivative support is at a fixed positive distance $g$ from $\supp\chi$. Let $h=T-t$, $c=\frac{g}{100}$, and $N=\frac{c}{h}$. For a fixed $t<T$ and this fixed $N$, write the backward Duhamel formula from a time $b\in(t,T)$. This formula is an $L^2$ identity on $[t,b]$: there the source $[\Delta,\phi]u$ is in $L^1_tL^2_x$, and the formula follows by subtracting the two localized equations. The free term, after multiplication by $\chi P_{\le N}$, tends to zero strongly as $b\uparrow T$. In fact,
\[
 \chi P_{\le N}\U(t-b)z(b)=\chi P_{\le N}\U(t-T)\U(T-b)z(b).
\]
The last factor converges weakly to zero: test against an $L^2$ function and use strong continuity of the free group together with boundedness of $z(b)$. The operator $\chi P_{\le N}\U(t-T)$ is Hilbert--Schmidt, since $\chi\in L^2$ and the multiplier has compact frequency support and belongs to $L^2_\xi$. Compactness therefore gives the claimed strong convergence. In this passage to the future endpoint, $t$ and $N$ remain fixed; no limit in the frequency parameter is taken.

For the source term, $|t-s|N\le c$ for $s\in[t,T)$. Transfer the divergence to the kernel and use \eqref{eq:nonstatuniform}. The coefficient products have bounded $L^1$ norms by mass conservation and the bounded derivative support. Exactly as in \eqref{eq:lowH}, now in $L^2(\supp\chi)$, the localized source contribution is bounded by $Ch$, independently of $b$. Taking $b\uparrow T$ proves $\norm{\chi P_{\le N}z(t)}_2\le Ch$.

 \textit{Step 3: high frequencies and time integration.}
The multiplier commutator satisfies
\[
 \norm{[P_{\le N},\chi]}_{2\to2}\le C_\chi N^{-1}.
\]
Indeed, the absolute first moment of the scaled Schwartz kernel is $\frac{C}{N}$ and $|\chi(x)-\chi(y)|\le\norm{\nabla\chi}_\infty |x-y|$. Schur's test gives the bound. Consequently
\begin{equation}\label{eq:lowz}
 \norm{P_{\le N}(\chi z)(t)}_2\le Ch+C_\chi N^{-1}\norm{z(t)}_2\le C'h.
\end{equation}
By the frequency support of $P_{\le N}$, its $H^{\frac{1}{2}}$ norm is bounded by $C(1+N)^{\frac{1}{2}}$ times its $L^2$ norm. For $t$ sufficiently near $T$ (so $N\ge1$), \eqref{eq:lowz} thus yields an $O(h^{\frac{1}{2}})$ bound. The low-frequency part of $\chi v$ has $H^{\frac{1}{2}}$ norm no larger than that of $\chi v$, since $0\le\varphi\le1$. Also $\chi u=\chi z+\chi v$. In particular, for $h$ sufficiently small the square of the low-frequency $H^{\frac{1}{2}}$ norm of $\chi u$ is at most $2\norm{\chi v(t)}_{H^{\frac{1}{2}}}^2+C h$ for almost every $t$. For the high frequencies of $\chi u$, Plancherel and the vanishing of $1-\varphi\!\left(\frac{\xi}{N}\right)$ for $|\xi|\le N$ give
\begin{equation*}
 \norm{P_{>N}(\chi u)(t)}_{H^{\frac{1}{2}}}^2\le C N^{-1}\norm{\chi u(t)}_{H^1}^2\le C_\chi h\left(\Mass+\int_{\supp\chi}|\nabla u|^2dx\right).
\end{equation*}
This is integrable near $T$ by \eqref{eq:exteriorpair}. The low-frequency bounds are square integrable there, and the part of the interval away from $T$ is covered by the local $H^1$ theory. This proves \eqref{eq:half}.
\end{proof}

We are now ready to complete the proof of the main result. 

\begin{proof}[\textbf{Proof of Theorem~\ref{thm:main}}]
\textit{Step 1: strong exterior convergence and uniqueness of the terminal measure.}
For any real $\chi\in C_c^\infty(\R^d\setminus S)$, the function $w=\chi u$ solves
\[
 (i\partial_t+\Delta)w=-\chi F(u)+[\Delta,\chi]u.
\]
The first source belongs to $L^{q'}$ by \eqref{eq:exteriorpair}. The second has fixed compact support and belongs to $L_t^2H_x^{-\frac{1}{2}}$: take a second cutoff equal to one near $\supp\nabla\chi\cup\supp\Delta\chi$ and supported away from $S$, use Proposition~\ref{prop:half}, and use the boundedness of a first-order operator with smooth bounded coefficients from $H^{\frac{1}{2}}$ into $H^{-\frac{1}{2}}$. For $s<t<T$, Duhamel's formula, dual Strichartz, and \eqref{eq:duality} give
\begin{align*}
& \norm{\U(-t)w(t)-\U(-s)w(s)}_2\\
 &\quad \le C_d\norm{\chi F(u)}_{L^{q'}((s,t)\times\R^d)} +C_{\chi,T}\norm{[\Delta,\chi]u}_{L_t^2H_x^{-\frac{1}{2}}((s,t))}.
\end{align*}
Both terms on the right tend to zero uniformly as $s,t\uparrow T$, by absolute continuity of the corresponding integrals. Thus $\U(-t)w(t)$ is Cauchy in $L^2$. The strong continuity of $\U(t)$ gives a strong $L^2$ terminal value for $w$. Its weak terminal value, by \eqref{eq:weaktrace}, is $\chi u^*$; hence the two limits agree. For each $\rho>0$, approximate the exterior of the balls of radius $\rho$ inside a large fixed ball by a cutoff that equals one there and is supported a positive distance from $S$. Proposition~\ref{prop:tight} controls the remaining tail, as does $u^*\in L^2$. We have proved
\begin{equation}\label{eq:strongS}
 \lim_{t\uparrow T}\norm{u(t)-u^*}_{L^2(\Omega_\rho)}=0\quad(\rho>0).
\end{equation}

Exterior convergence does not yet determine the mass at each point of $S$. Let $\psi\in C_c^\infty(\R^d)$ be real-valued and constant near every point of $S$. The mass continuity equation gives
\[
 \frac{d}{dt}\int_{\R^d}\psi|u|^2dx=2\Ima\int_{\R^d}\overline u\,\nabla\psi\cdot\nabla u\,dx.
\]
Choose $\chi=1$ in a neighborhood of $\supp\nabla\psi$, with $\chi$ smooth and compactly supported away from $S$. On the support of $\nabla\psi$ we have $\nabla(\chi u)=\nabla u$ and $\chi u=u$. Thus the right side can be estimated by the $H^{\frac{1}{2}}$--$H^{-\frac{1}{2}}$ duality pairing between $\chi u$ and $\nabla\psi\cdot\nabla(\chi u)$. Since smooth multiplication is bounded on $H^{-\frac{1}{2}}$, its absolute value is at most $C_\psi\norm{\chi u}_{H^{\frac{1}{2}}}^2$. Proposition~\ref{prop:half} makes it integrable on $(0,T)$, including the terminal tail. Thus every such mass moment has a finite limit. These test functions are dense in $C_0(\R^d)$ in the uniform norm: first approximate by a compactly supported smooth function and replace it by its value at each point of $S$ on sufficiently small disjoint neighborhoods using smooth cutoffs. The replacement error is controlled by uniform continuity. Uniform mass and spatial tightness then show that all measures in $\mathcal C$ coincide, and the full family $\mu_t$ converges narrowly to the same measure $\mu_T$. Equation \eqref{eq:strongS} identifies its restriction to $S^c$ with $|u^*|^2dx$. We obtain
\begin{equation}\label{eq:measureS}
 \mu_T=|u^*|^2dx+\sum_{a\in S} m_a\delta_a,\quad
 m_a\ge0,\quad \Mass=\norm{u^*}_2^2+\sum_{a\in S}m_a.
\end{equation}

 \textit{Step 2: the uniform subthreshold scattering bound and exclusion of small atoms.}
We first record the uniform scattering bound needed for perturbation. For $m\ge0$ let
\[
 \mathfrak S_d(m)=\sup\left\{
 \|z\|_{L^q(I\times\R^d)}^q:
 z\text{ is a maximal-lifespan }L^2\text{ solution on }I,\ \Mass(z)\le m
 \right\}.
\]
This is the squared-mass convention in \cite{tvz}*{(4)}. The critical-mass reduction in \cite{tvz}*{Theorem~1.13} gives a threshold $m_c>0$ below which $\mathfrak S_d$ is finite. If $m_c<\infty$, there is a solution of mass $m_c$ with infinite scattering size. The standing wave $e^{it}Q$ gives $m_c\le \Mass_Q$, while Dodson's theorem \cite{dodson} excludes $m_c<\Mass_Q$. Consequently, for every $m'<\Mass_Q$,
\begin{equation}\label{eq:dodson}
 \norm z_{L^q(\R\times\R^d)}\le B(d,m'):=\mathfrak S_d(m')^{\frac{1}{q}}<\infty
 \quad\text{whenever }\Mass(z)\le m'.
\end{equation}
All such solutions are global by the same below-threshold theory. This is also the uniform estimate in Dodson's proof, where the parameter in \cite{dodson}*{Section~2, (2.10)} is the $L^2$ norm rather than its square. The bound in \eqref{eq:dodson} is uniform over the whole mass ball and all initial times, in every $d\ge1$.

Assume, for a contradiction, that some $a\in S$ has $0<m_a<\Mass_Q$. Choose $r>0$ so small that $\overline B(a,4r)$ contains no other point of $S$ and
\[
 m_a+\int_{B(a,4r)}|u^*(x)|^2dx<\Mass_Q.
\]
Take $0\le\eta\le1$ smooth, equal to one on $B(a,2r)$, supported in $B(a,4r)$. Its transition region is a fixed positive distance from every point of $S$, including the support of $F(\eta u)-\eta F(u)$. The measure convergence in \eqref{eq:measureS} yields $\Mass(\eta u(t))\le m'<\Mass_Q$ for all sufficiently late times, with a fixed strict bound $m'$. Write $w=\eta u$. Then
\begin{align*}
 (i\partial_t+\Delta)w+F(w)&=e_1+e_2,\\
 e_1&=[\Delta,\eta]u,\quad e_2=F(\eta u)-\eta F(u).
\end{align*}
By \eqref{eq:exteriorpair} and Proposition~\ref{prop:half}, the compactly supported source $e_1$ belongs to $L^2_t H_x^{-\frac{1}{2}}((0,T))$, while $e_2\in L^{q'}((0,T)\times\R^d)$. Both are supported away from $S$. Set
\[
 \varepsilon_s=\norm{e_1}_{L_t^2H_x^{-\frac{1}{2}}((s,T))}+\norm{e_2}_{L^{q'}((s,T)\times\R^d)}\longrightarrow0\quad(s\uparrow T).
\]
The retarded integral of $e_1+e_2$ from the left endpoint of any interval $J\subset[s,T)$ has $\X(J)$ norm at most $C_\eta\varepsilon_s$ by \eqref{eq:strichartz} and \eqref{eq:dualsmooth}, with $C_\eta$ independent of $J,s$. This is the error norm needed for the perturbation; we do not assume that the derivative source itself lies in $L^{q'}$.

Let $v_s$ be the global solution of the exact nonlinear equation with $v_s(s)=w(s)$. Its mass is at most $m'$, and by \eqref{eq:dodson} its full critical norm is bounded independently of $s$. Fix a small number $\gamma>0$ as specified below. By \eqref{eq:nonlineardifference}, the nonlinear difference estimate holds for every dimension. Partition $[s,T)$ into at most $K=1+\left\lceil\left(\frac{B(d,m')}{\gamma}\right)^q\right\rceil$ intervals $J$ with $\norm{v_s}_{L^q(J\times\R^d)}\le\gamma$. Put $z=w-v_s$. For every compact initial subinterval $J'=[a,b']$ of one such interval, Duhamel's formula yields
\begin{equation}\label{eq:stability}
 \norm z_{\X(J')}\le C\norm{z(a)}_2+C_\eta\varepsilon_s
 +C(\gamma^p+\norm z_{L^q(J'\times\R^d)}^p)\norm z_{L^q(J'\times\R^d)}.
\end{equation}
Enlarge $C,C_\eta$ if needed so that $C,C_\eta\ge1$; both are independent of $s,J'$. Fix $\gamma,\rho>0$ with $C\gamma^p\le\frac{1}{4}$ and $C\rho^p\le\frac{1}{4}$, and put $D=2C\ge2$. The upper bound $K$ on the number of intervals is now fixed independently of $s$. If $A=C\norm{z(a)}_2+C_\eta\varepsilon_s\le\frac{\rho}{4}$, continuity of the $\X(J')$ norm as $b'$ increases rules out its reaching $\rho$: at such a first time \eqref{eq:stability} would give $\rho\le A+\frac{\rho}{2}<\rho$. Absorption then gives $\norm z_{\X(J')}\le2A$. Starting at $z(s)=0$, denote the successive endpoint errors in $L^2$ by $E_j$. The recurrence $E_{j+1}\le D E_j+2C_\eta\varepsilon_s$ gives $E_j\le 2C_\eta\varepsilon_s D^j$ as long as the bootstrap applies. In particular, the single sufficient condition
\[
 C_\eta\varepsilon_s\le\frac{\rho}{8D^{K+1}}
\]
implies $CE_j+C_\eta\varepsilon_s\le\frac{\rho}{4}$ at every step. By absolute continuity of the source norms this condition holds when $s$ is sufficiently close to $T$. The estimates are first applied on compact initial subintervals of each piece, and then extended to their endpoints below $T$ by continuity and to the last interval by exhaustion. Hence $w\in L^q([s,T)\times\R^d)$.

Since $F(w)\in L^{q'}$ and the two sources have vanishing terminal tail norms, another application of the $L^2$ Cauchy estimate in the interaction representation gives strong $L^2$ convergence of $w(t)$ to its weak limit $\eta u^*$. But \eqref{eq:measureS} gives
\[
 \lim_{t\uparrow T}\norm{w(t)}_2^2=\norm{\eta u^*}_2^2+m_a,
\]
a contradiction. Every nonzero $m_a$ is therefore at least $\Mass_Q$.

 \textit{Step 3: existence of a positive atom and $H^1$ continuation.}
At least one atom must have positive mass. Otherwise, \eqref{eq:measureS} gives $\norm{u^*}_2^2=\Mass$, and the weak convergence in \eqref{eq:weaktrace} becomes strong convergence in $L^2(\R^d)$. The local $L^2$ theory then extends the solution beyond $T$. To contradict maximality in $H^1$, we combine this extension with persistence of regularity. Choose $\tau>0$ so that the free evolution $\U(t-T)u^*$ has sufficiently small critical norm on $[T-\tau,T+\tau]$. Since $\U(T-s)u(s)\to u^*$ strongly as $s\uparrow T$, the homogeneous Strichartz estimate gives the same smallness for the free evolution from $u(s)$ on $[s,T+\tau]$, provided $s<T$ is sufficiently close to $T$. The small-data contraction then produces a solution on $[s,T+\tau]$ with finite critical norm. By uniqueness, it agrees with the original solution on $[s,T)$. Its data at time $s$ belong to $H^1$, so Lemma~\ref{lem:persistence} gives
\[
 v\in C([s,T+\tau];H^1).
\]
This extends the original $H^1$ solution beyond $T$, a contradiction.

 \textit{Step 4: identification of the concentration set and completion.}
We have proved that $\mu_T$ has at least one positive atom. Let $(\mu,S)$ be the maximizing pair selected in Proposition~\ref{prop:fixed}. Since the terminal measure is now unique, $\mu=\mu_T$. If $H_k=0$, then every measure in $\mathcal C$, in particular $\mu_T$, assigns zero mass to every singleton; hence $\mu_T(S)=0$. By \eqref{eq:measureS}, all atoms of $\mu_T$ are supported in $S$, so $\mu_T$ has no positive atoms. This contradicts the positive-atom conclusion above. Therefore $H_k>0$. In this case, zero-mass points were removed from $S$, so every point of $S$ is a positive atom of $\mu_T$. The subthreshold argument shows that each such atom has mass at least $\Mass_Q$. Since \eqref{eq:measureS} excludes atoms outside $S$, the set $S$ is precisely the set of positive atoms of $\mu_T$. It is therefore unique, and its cardinality satisfies
\[
 1\le J\le\frac{\Mass-\Mass(u^*)}{\Mass_Q}.
\]
The exterior estimates \eqref{eq:exteriorpair} and \eqref{eq:half} therefore hold for this very set $S$, which establishes \eqref{eq:mainregularity}. The weak limit \eqref{eq:weaktrace}, the strong limit \eqref{eq:strongS}, and the mass identity \eqref{eq:measureS} complete the proof of Theorem~\ref{thm:main}.
\end{proof}

\section*{Acknowledgments}
This work was partially supported by the National Key Research and Development Program of China (Grant No.~2023YFC2206100), the National Natural Science Foundation of China (Grant No.~12231008), and the Fundamental Research Funds for the Central Universities (Grant No.~2026BRSXB003).

\section*{Declarations}
\noindent\textbf{Data availability.} No datasets were generated or analyzed in this study.

\noindent\textbf{Competing interests.} The author declares no competing interests.

\noindent\textbf{Use of generative AI.} The author used OpenAI Codex to assist in developing and checking parts of the mathematical arguments and in editing the manuscript. The author takes responsibility for the final content.

\end{document}